\documentclass[12pt]{article}
\usepackage[top=2.5cm,left=2cm,right=2cm]{geometry}

\usepackage{hyperref}
\title{
Solvability of Schr\"odinger Equation under Small Carleson Perturbation}
\author{Xiao Botian, Tang Lin}
\date{}

\usepackage{appendix}
\usepackage{amsfonts}
\usepackage{amsmath}
\usepackage{amsthm}
\usepackage{amssymb}
\usepackage{esint}
\usepackage{enumitem}
\newtheorem{theorem}{Theorem}[section]
\newtheorem{lemma}[theorem]{Lemma}
\newtheorem{corol}[theorem]{Corollary}

\newtheorem{remark}{Remark}[section]

\newcommand{\reals}{\mathbb{R}}
\newcommand{\cplx}{\mathbb{C}}
\newcommand{\rn}{\mathbb{R}^n}
\newcommand{\rr}{\mathbb{R}^{n+1}}

\newcommand{\rnp}{\mathbb{R}^{n+1}}

\newcommand{\lnorm}{\left\|}
\newcommand{\rnorm}{\right\|}
\newcommand{\labs}{\left|}
\newcommand{\rabs}{\right|}
\newcommand{\defeq}{\overset{\textup{def}}{=}}
\newcommand{\supp}{\textup{supp}\,}

\newcommand{\dist}{\textup{dist}\,}

\newcommand{\brackets}[1]{\left(#1\right)}
\newcommand{\absvalue}[1]{\left|#1\right|}
\newcommand{\rref}[1]{(\ref{#1})}

\newcommand{\DIV}{\,\textup{div}\,}
\newcommand{\tilN}{\tilde{\mathcal{N}}}
\newcommand{\calS}{\mathcal{S}}
\newcommand{\calN}{\mathcal{N}}
\newcommand{\average}{\textup{Avg}\,}
\newcommand{\Avg}[1]{\underset{#1}{\average}}
\begin{document}
\allowdisplaybreaks[4]
\maketitle
\begin{abstract}
    In this paper we use layer potential method to obtain the solvability of Neumann and Regularity problems of Schr\"odinger equation $-\DIV(A(x,t)\nabla u(x,t))+V(x)u(x,t)=0$ on the half space  where the coefficient $A(x,t)$ is the sum of a $t$-independent matrix and a matrix $A(x,0)$ with small Carleson norm and $V$ in Reverse H\"older class $\mathcal{B}_q$, provided that the corresponding problems for the equation with coefficient $A(x,0)$ are solvable. We argue by giving a square function bound for the total derivative of the single layer potential and demonstrating the boundedness on tent spaces of operators involving the derivatives of the single layer potential.
    
\end{abstract}

\section{Introduction}

Consider the generalized Schr\"odinger equation of divergence form,
\begin{equation}\label{the main equation}
    \mathcal{L}u=-\DIV(A(x,t)\nabla u(x,t))+V(x)u(x,t)=0,
\end{equation}
where the non-negative potential $V(x)$ is independent of $t$ and $V\in \mathcal{B}_q$ being the reverse H\"older class. Equivalently saying, \rref{the main equation} is a second order elliptic equation with zeroth order term. Such equations appear when a change of variable is applied on the classical Schr\"odinger equation $-\Delta u+Vu=0$, and have attracted some researchers recently, see \cite{MorrisTurner,GengSchrodinger}.

We mainly focus on equations with uniform elliptic coefficient $A(x,t)$ given by
$$A(x,t)=A(x,0)+\tilde{A}(x,t),$$ that is a $t$-independent matrix $A_0(x)=A(x,0)$ plus a perturbation matrix $\tilde{A}(x,t)$ with sufficiently small Carleson norm $\|\tilde{A}\|_{\mathbf{T}^\infty}<\epsilon_0$, dependent on both $x$ and $t>0$. We stipulate that the coefficient is extended as an even function on $t$, namely $A(x,-t)=A(x,t)$. We also assume that the matrix $A_0$ ensures the DG-N-M property of weak solutions for both the equation $-(\DIV A_0\nabla w)=0$ and its adjoint $-(\DIV A_0^\ast\nabla w)=0$.

Elliptic equations in the form $-\DIV(A\nabla w)=0$ has been studied by and \cite{KenigPipher}, where they proved the solvability for Neumann problem $(N)_p$ and Regularity problem $(R)_p$ for $1<p<2+\varepsilon$ with radially independent $A$ on the unit ball, and the stability of solvability under perturbations of small Carleson measure norm. In \cite{KenigPipher2} solvability of $(N)_p$ and $(R)_p$ was also considered for Carleson perturbation of general elliptic coefficient matrices, not necessarily $t$-independent. On the Dirichlet problems $(D)_{p^\prime}$ and $(D)_{\Lambda_\mathcal{L}^\beta}$, \cite{MethodOfLayerPotential} also proved their unique solvability for complex perturbation of real symmetric $t$-independent coefficients, by treating them as the dual of $(N)_p$. 

The case of elliptic equations when the coefficient $A$ dependent on $t$ is worth studying, and the most frequently studied case is small Carleson perturbation of a $t$-independent coefficient or itself satisfying a gradient Carleson condition. The $L^2$ problem for the elliptic equation with $V\equiv 0$ is studied in Auscher et al. \cite{WeightedMaximalRegularityAuscher,WeightedMaximalRegularityAuscher2} and \cite{MourgoglouBoundaryLayers}. Using the method of layer potential, Hofmann-Mayboroda-Mourgoglou \cite{SmallCarleson} presents an affirmative answer to the solvability of Dirichlet, Neumann and regularity problem for a Carleson perturbation of a $t$-independent coefficient whose corresponding boundary value problems are solvable. Their proof involves a square function estimate for the operator $\nabla \calS \DIV$ involving total derivative of layer potentials, and boundedness on tent spaces of several Riesz-type operators. 

For the Schr\"odinger equation, various research has been conducted on the classical equation $-\Delta u+Vu=0$, for example \cite{NeumannSchShen,NeumannSchTao,RegSchrodingerTao}. For the case when the coefficient matrix is independent of $t$, $L^2$ solvability of $(N)_2$ and $(R)_2$ was proved in \cite{MorrisTurner} for Hermitian coefficient $A$ or block form matrix $A$, namely \begin{equation*}
     A(x)=\begin{pmatrix}
         A_{\parallel\parallel}(x) & 0 \\
         0 & A_{\perp \perp}(x)
     \end{pmatrix},
 \end{equation*}
 up to an $L^\infty$ perturbation independent of $t$.
 It remains for us to establish an $L^p$ solvability theory for with $t$-independent coefficient matrix perturbed by small Carleson matrix. 
 
 Regarding the Dirichlet problem for Schr\"odinger equation, Huang-Li-Liu \cite{CampanatoSobolevSchrodinger} studied the solvability of classical Schr\"odinger equation on $\rnp_+$ by semigroup method, with boundary data in Campanato-Sobolev spaces which are generalized  from $\textup{BMO}_\mathcal{L}$ and $\Lambda_\mathcal{L}^\beta$,where the authors derive the pointwise Poisson kernel estimate from the heat kernel estimate for $-\Delta+V$. Jiang-Li \cite{JiangLiSchrodinger} studied $\textup{BMO}_\mathcal{L}$ Dirichlet problem of Schr\"odinger equation on more general metric space, including those equations on $\rnp_+$ with real symmetric block form coefficients, based on heat kernel estimate method used in \cite{CampanatoSobolevSchrodinger}.

We say the problem $(N)_p$, $(R)_p$, $(D)_p$ or $(D)_{\Lambda^\beta_\mathcal{L}}$ is solvable by layer potentials, if the operator
\begin{equation}
    \begin{array}{lcr}
        \frac{I}{2}+\tilde{\mathcal{K}}:H^p_\mathcal{L}\rightarrow H^p_\mathcal{L},& \calS:H^p_\mathcal{L}\rightarrow H^{1,p}_V,\\
        \frac{I}{2}-{\mathcal{K}}:H^p_\mathcal{L}\rightarrow H^p_\mathcal{L},\, \textup{or}&\frac{I}{2}-{\mathcal{K}}:\Lambda^\beta_\mathcal{L}\rightarrow\Lambda^\beta_\mathcal{L}
    \end{array}\label{layer potential operators list}
\end{equation} 
is invertible respectively.

We are now in a position to give the main result of this chapter.
\begin{theorem}\label{MainTheoremChap4}
    Given any $A_0(x)$ independent of $t$, suppose DG-N-M condition is satisfied for both $A_0$ and $A_0^\ast$, and $V\in \mathcal{B}_q$ with $q\ge \frac{n+1}{2}$.
    
    Then there exist $\varepsilon>0$, $0<\delta<1$ dependent on dimension, ellipticity constants, DG-N-M constants and $[\![V]\!]_q$, given any $\frac{n}{n+\delta}<p<2+\varepsilon$, if the problem $(N)_p$ or $(R)_p$ is solvable by layer potential methods for coefficient $A_0$, then there exists an $\epsilon_0>0$ depending on dimension, ellipticity constants, DG-N-M constants, $[\![V]\!]_q$ and the inverse norm of corresponding layer potential operator in \rref{layer potential operators list}, such that for any $A(x,t)=A_0(x)+\epsilon_0\tilde{A}(x,t)$ where $\left\|\tilde{A}\right\|_{T^\infty}\le 1$ the corresponding problem $(N)_p$ or $(R)_p$ is solvable by layer potential methods. 
    
    Also, if $(D)_{p^\prime}$ or $(D)_{\Lambda^\beta_\mathcal{L}}$ is solvable for $A_0$ and $1<p<2+\varepsilon$ or $0\le \beta<\delta$ by layer potential, then there exists an $\epsilon_0>0$ such that for any $A(x,t)=A_0(x)+\epsilon_0\tilde{A}(x,t)$ where $\left\|\tilde{A}\right\|_{T^\infty}\le 1$, the problem $(D)_{p^\prime}$ or $(D)_{\Lambda^\beta_\mathcal{L}}$ is also solvable by layer potential. 
\end{theorem}

Recalling relevant results in \cite{XTangSchrodinger}, we also have the following corollary,
\begin{corol}
    Suppose $A_0$ is a uniformly elliptic matrix,real symmetric or a block form matrix which satisfies DG-N-M properties with H\"older exponent $\alpha$ for weak solution to $-\DIV(A\nabla w)=0$ and $-\DIV(A^\ast \nabla w)=0$. Also suppose $V\in \mathcal{B}_q$ with $q\ge \frac{n+1}{2}$.
    
    Then there exists a $0<\delta<1$ and $\epsilon_0>0$ dependent on the dimension, ellipticity constant, DG-N-M constants and $[\![V]\!]_q$, for any matrices $\tilde{A}(x),\tilde{\tilde{A}}(x,t)$ satisfying $\left\|\tilde{A}(x)\right\|_\infty\le 1$ and $\left\|\tilde{\tilde{A}}\right\|_{\textbf{T}^\infty}\le 1$, and $A=A_0+\epsilon_0 \tilde{A}+\epsilon_0 \tilde{\tilde{A}}$, the problem $(N)_p$ and $(R)_p$ are uniquely solvable by layer potential for $\frac{n}{n+\delta}<p\le 2$, and $(D)_{p^\prime}$ is uniquely solvable for $1<p\le 2$. The problem $(D)_{\Lambda^\beta_\mathcal{L}}$ is solvable for $0\le\beta<\alpha$.
\end{corol}

The paper is organized in the following way. In Section \ref{squarefunctionestimate4} we deal with the case when $A=A_0(x)$ independent of $t$. We proved the tent space estimates for the layer potentials as well as $H^p_\mathcal{L}$ estimates for the boundary value of them. Especially, we estimate square function and Carleson norms for $\nabla_V \calS\DIV_V f$ and give $H^p_\mathcal{L}$ bound for $\partial_\nu \mathcal{L}^{-1} \DIV_V f$, which are novelties. In Section \ref{tentspaceestimate4}, we prove the corresponding tent space estimates for the perturbed operators. What is new to us is that we obtained Carleson estimate for $t\nabla_V \mathcal{D}f$ and $\Lambda_\mathcal{L}^\beta$ bounds for double layer potential.  Finally in Section \ref{solvabilityanduniqueness4} we prove the invertibility of boundary layer operators(thus finish the proof of Theorem \ref{MainTheoremChap4}), and discuss the uniqueness of solution and the existence of double layer potential at the boundary as well.

\section{Preliminaries}

\subsection{Basic Notations}

Let the dimension $n\ge 3$ and $(x,t)\in \rn\times \reals$.
Let $|S|$ represent the Lebesgue measure of a point set $S$, and $\Avg{S}f=\fint_S f=\frac{1}{|S|}\int f$. Suppose $V(x)\in \mathcal{B}_q(\rn)$ with $q>1$ is a reverse H\"older potential, i.e. $V$ satisfies the inequality

\begin{equation*}
    \brackets{\fint_Q V(x)^q dx}^\frac{1}{q}\le C\fint_Q V(x) dx
\end{equation*}
for every cube $Q=Q_r(x)\subset \rn$ of radius $r$ and centered at $x$. The infimum for such constant $C$ is denoted by $[\![V]\!]_q$. By the property of reverse H\"older functions, we know $V^\delta$ are all reverse H\"older functions in $\mathcal{B}_{\frac{q}{\delta}}$ for $0<\delta<q$, with constants depending on $[\![V]\!]_q$ and $\delta$, and  if $V(x)\in \mathcal{B}_q(\rn)$ with $q>1$, then $V(x)\in \mathcal{B}_{q+\epsilon}(\rn)$  for some  $\epsilon>0$.

In the situation when $q\ge \frac{n}{2}$ we recall the well-known maximal function $m_V(x)$ in \cite{LpShen} defined by \begin{align*}
    m_V(x)=\inf\left\{\frac{1}{r}>0\Big| \int_{Q_r(x)} V(\xi)d\xi\le  r^{n-2}\right\},
\end{align*}and 
\begin{equation}\label{property of mv}
    \frac{c m_V(x)}{\left(1+|x-y|m_V(x)\right)^{\frac{\kappa_0}{\kappa_0+1}}}\le m_V(y)\le Cm_V(x)\left(1+|x-y|m_V(x)\right)^{\kappa_0},
\end{equation}
for some constant $\kappa_0>0 $,implying that $m(x)\sim m(y) $ for $x\sim y$. We also write $\rho(x)=\frac{1}{m_V(x)}$ for the critical radius function. By \cite{LpShen} we know that the function \begin{equation}
    r^2\fint_{Q_r(x)}V(\xi)d\xi\le C(rm_V(x))^{\delta_0}, \label{zeta}
\end{equation} if $r<C\rho(x)$, where $\delta_0 =2-\frac{n}{q}$.

According to the results in \cite{BenAli} and \cite{MorrisTurner}, the local Fefferman-Phong inequality for $1\leq p<\infty$ and $V^\frac{p}{2}\in \mathcal{B}_{q}(\rn)$ with $q>1$
 \begin{equation}\label{localfeffermanphong}
     \min\left\{\frac{1}{r^p},\fint_{Q_r(x_0)}V^\frac{p}{2}(\xi)d\xi \right\}\int_{Q_r(x_0)} |F(x)|^pdx\le C \int_{Q_r(x_0)} \brackets{|\nabla F|^p+V^\frac{p}{2}|F|^p}dx
 \end{equation}
 describe the relations between the $L^p$ norm of a $W^{1,p}_V$ function $F$ and its total derivative $\nabla_V F$. where the constant $C$ depends on $n, p, q$ and $\left[\!\left[V^\frac{p}{2}\right]\!\right]_q$.

About function spaces, the Hardy space $H^p_\mathcal{L}$ is defined by $\rho$-local maximal function
\begin{align}
        \mathcal{P}_\rho f(x)=\sup_{0<t<\rho(x)}\absvalue{\int_{Q_r(x_0)}\varphi_t(x-\xi)f(\xi)d\xi}\label{definitionofPV}
    \end{align}
    and $H^p_\mathcal{L}=\left\{f\Big|\|f\|_{H^p_\mathcal{L}}\defeq \|\mathcal{P}_{\rho} f\|_{p}<\infty\right\}$.
The space $H^p_{\mathcal{L}}$ can also be described via atom decomposition, where atoms are defined as function $a$ satisfying the following condition,
\begin{itemize}
    \item[(i)] $\supp a(x) \subset Q_r(x_0)$ with $r\le \gamma_0\rho(x_0)$ for some $\gamma_0>1$,
    \item[(ii)] $\|a\|_2\le C r^{\frac{n}{2}-\frac{n}{p}} $,
    \item[(iii)] $ \int_{\rn} a(x)dx=0$ for $r\le \rho(x_0)$.
\end{itemize}
for some positive constant $C$. The space $H^p_{\mathcal{L},\textup{at}}$ is defined as a subspace of distributions as follows.
\begin{equation*}
    H^p_{\mathcal{L},\textup{at}}(\rn)=\left\{f=\sum_{k=1}^{\infty}\lambda_ka_k(x)\in\mathcal{D}^\prime(\rn)\mid\|f\|_{H^p_\mathcal{L},\textup{at}}^p\defeq\sum_{k=1}^{\infty}|\lambda_k|^p<\infty\right\},
\end{equation*}
and it is exactly the same space as $H^p_{\mathcal{L}}$ according to \cite{BuiDuongHardySpace}.
    
The Sobolev space $\dot{W}^{1,p}_V(\rn)=\dot{W}^{1,p}(\rn)\cap L^p\left(\rn,V^\frac{p}{2}dx\right)$ associated with $\mathcal{L}$ has a corresponding endpoint space, the Hardy-Sobolev space $H^{1,p}_V$ defined as 
\begin{equation*}
    H^{1,p}_V(\rn)=\left\{f \mid \|f\|_{H^{1,p}_V}\defeq\|\nabla f\|_{H^p}+\lnorm V^\frac{1}{2}f\rnorm_p<\infty \right\}.
\end{equation*}
Note that for $1<p<\infty$ the space $H^{1,p}_V(\rn)=\dot{W}^{1,p}_V(\rn)$ is exactly the homogeneous Sobolev space.

 Finally, we consider the Campanato-type space $\Lambda^\beta _{\mathcal{L},p} $ associated with $\mathcal{L}$ defined for $1\leq p<\infty$ in \cite{BMOLbongioanni} as
\begin{align*}
    \Lambda^\beta _{\mathcal{L},p}(\rn)\defeq &\left\{f \mid\|f\|^p_{\Lambda^\beta _{\mathcal{L},p}}\defeq \sup_{r<\rho(x)}\frac{1}{r^{\beta }}\fint_{ Q_r(x)}\left|f(\xi)-\Avg{Q_r(x)} f\right|^pd\xi\right.\\&\left.+\sup_{r\ge \rho(x)}\frac{1}{r^{2\beta }}\fint_{ Q_r(x)} |f(\xi)|^p d\xi< \infty\right\}.
\end{align*}
 We write $\Lambda_\mathcal{L}^\beta=\Lambda_{\mathcal{L},2}^\beta$. From Proposition 3 in \cite{BMOLbongioanni}, we know that 
$$\|f\|_{\Lambda^\beta _{\mathcal{L}}(\rn)}\sim \|f\|_{\Lambda^\beta _{\mathcal{L},p}(\rn)},\quad 1\leq p<\infty.$$
Note that $\Lambda^\beta_\mathcal{L}(\rn) $ is a subspace of $ \Lambda^\beta(\rn)$,  and the space is exactly the $BMO_\mathcal{L}$ space when $ \beta=0$.

\subsection{The Fundamental Solution}

Suppose the coefficient matrix $A(x,t)$ and its adjoint $A^\ast(x,t)$ are nice enough to ensure the De Giorgi-Nash-Moser condition is satisfied for the weak solutions of $-\DIV(A\nabla w)=0$ and $-\DIV(A^\ast \nabla w)=0$, that is to say,
\begin{align}
        \sup_{Q_r(x_0,t_0)} |w| &\le C_\sigma \brackets{\fint_{Q_{\sigma r}(x_0,t_0)} |w|^2}^\frac{1}{2},\label{boundednesselliptic}\\
         |w(X)-w(Y)| &\le C_\sigma\frac{|X-Y|^{\alpha_0}}{r^{\alpha_0}} \brackets{\fint_{Q_{\sigma r}(x_0,t_0)} |w|^2}^\frac{1}{2},\label{holderelliptic}
    \end{align}
then the local bound holds for the equation \rref{the main equation} and its adjoint holds with an extra decaying factor involving $m_V(x_0)$, namely
\begin{align}
    \sup_{Q_r(x_0,t_0)} |u| \le& \frac{C_N}{(1+rm_V(x_0) )^{N}} \brackets{\fint_{ Q_{\sigma r}(x_0,t_0)} |u|^2}^\frac{1}{2}\label{boundedness with decay}\\
    \sup_{X,Y\in Q_r(x_0,t_0)} |u(X)-u(Y)| \le& \frac{C_N|X-Y|^\alpha}{(1+rm_V(x_0) )^{N}r^\alpha} \brackets{\fint_{Q_{\sigma r}(x_0,t_0)} |u|^2}^\frac{1}{2}\label{holder with decay}
\end{align}
for every $N\ge 0$. 

The fundamental solution $\Gamma(x,t|\xi,\tau)$  of  $\mathcal{L}$ exists, which  satisfies the equation $\mathcal{L}_{x,t}\Gamma(x,t|\xi,\tau)=\delta_{\xi ,\tau}(x,t)$ in the sense of distribution.
The fundamental solution and its derivatives satisfy the following estimates,
 \begin{align} 
        & |\Gamma(x,t|\xi,\tau)|\le \frac{C_N}{(1+(|x-\xi|+|t-\tau|)m_V(x))^N (|x-\xi|+|t-\tau|)^{n-1}},\\
                &|\partial_t^m\Gamma(x,t|\xi,\tau)|\le \frac{C_N}{(1+(|x-\xi|+|t-\tau|)m_V(x))^N (|x-\xi|+|t-\tau|)^{n-1+m}},\\
        &\labs\partial_t^m\brackets{\Gamma(x,t|\xi,\tau)-\Gamma(x^\prime,t^\prime|\xi,\tau)}\rabs\\&\le \frac{C_N (|x-x^\prime|+|t-t^\prime|)^\alpha}{(1+(|x-\xi|+|t-\tau|)m_V(x))^N(|x-\xi|+|t-\tau|)^{n-1+m+\alpha}},\\
        &\int_{\Theta_{2^kr}(x)}|\nabla_V\Gamma(x,t|\xi,\tau)|^2d\xi\le \frac{C_N2^{-kn}r^{-n}}{(1+2^krm_V(x))^N}, \\
        &\int_{\Theta_{2^kr}(x)}\labs \nabla _V \brackets{\Gamma(x^\prime,t^\prime|\xi,\tau)-\Gamma(x,t|\xi,\tau)}\rabs ^2 d\xi
        \le \frac{C_N 2^{-2k\alpha-kn}r^{-n}}{(1+2^krm_V(x))^N}.\label{gradientdifferenceholder}
\end{align}

The fundamental solution of $\mathcal{L}^\ast$ is $\Gamma^\ast(x,t|\xi,\tau)=\overline{\Gamma(\xi,\tau|x,t)}$, thus share the same estimates as above.

The existence of fundamental solution $\Gamma(x,t|\xi ,\tau)$ allows us to treat the single layer potential 
 \begin{equation*}
     \calS f(x,t)=\int_{\rn}\Gamma(x,t|\xi,0)f(\xi)d\xi
 \end{equation*}
and the double layer potential $(t\ne 0)$
\begin{equation*}
    \mathcal{D} f(x,t)=\int_{\rn}\overline{\partial_{\nu^\ast,\xi}\Gamma^\ast(\xi,0|,x,t)}f(\xi)d\xi
\end{equation*}
as integral operators with kernel, where $\partial_{\nu^\ast}$ denotes the adjoint exterior conormal derivative.

As is customary, we then define the single- and double-layer potential operators, associated $\mathcal{L}$, in the upper and lower half-spaces, $\rr_+$ and $\rr_-$, respectively, by
 \begin{align*}
     \calS^\pm f(x,t)=&\int_{\rn}\Gamma(x,t|\xi,0)f(\xi)d\xi,\quad (x,t)\in\rr_\pm,\\
    \mathcal{D}^\pm f(x,t)=&\int_{\rn}\overline{\partial_{\nu^\ast,\xi}\Gamma^\ast(\xi,0|x,t)}f(\xi)d\xi,\quad (x,t)\in\rr_\pm,
\end{align*}
and the boundary layer operator
$$\mathcal{K}=-\frac I 2+\partial_{\nu}\calS^+(\cdot,0)=\frac I 2-\partial_{\nu}\calS^-(\cdot,0).$$

The conormal derivative $\partial_\nu u$ is defined in the sense of distribution as
\begin{align*}
            \int_{\rnp_+}(A\nabla u\nabla\Phi+Vu\Phi)dxdt=\int_{\rn}\partial_\nu u\cdot\varphi dx
 \end{align*}
 for every $\varphi\in C_c^\infty(\rn)$ and its extention to $\Phi\in C_c^\infty(\rnp)$, i.e., $\Phi(x,0)=\varphi(x)$.

\subsection{Tent Spaces}

Several function spaces on the half space $\rnp_+$ are essential to the research of boundary value problems. For $q\ge 1$ we define the area fucntion $ \mathcal{A}_q(u)(x)=\left(\int_0^\infty\int_{|y-x|\le \gamma t}|u|^q\frac{dydt}{t^{n-1}}\right)^\frac{1}{q}$ and $\mathcal{A}_\infty(u)(x)=\sup_{|y-x|<\gamma t}|u(x,t)|=\calN(u)(x)$, then we can define tent spaces as
\begin{align*}
    T_q^p=&\left\{u \mid \|\mathcal{A}_q(u)\|_p<\infty\right\},\\
     \tilde{T}_q^p=&\left\{u \mid \| \mathcal{A}_q(\tilde{u})\|_p<\infty\right\}
\end{align*}
where $\tilde{u}(x,t)=\left( \fint_{Q_r(x,t)}|u|^2d\xi d\tau \right)^\frac{1}{2}$ for $r=\theta t,\,0<\theta<1$. The norms of tent spaces are the corresponding $L^p$ norms of the area function. 
Also, we write $\tilde{\mathcal{A}}_q(u)$ and $\tilde{\mathcal{N}}(u)$ for $\mathcal{A}_q\left(\tilde{u}\right)$ and $\mathcal{N}\left(\tilde{u}\right)$ respectively.

Writing $ T_Q=Q\times(0,r)$ the Carleson box above $Q=Q_r(x^\prime,0)$, by introducing the Carleson function $\mathcal{C}_{q,\alpha}(u)(x)=\sup_{x\in Q}\left(\frac{1}{|Q|^{1+\frac{q\alpha}{n}}}\int_{T_Q}|u|^q\frac{dydt}{t}\right)^{\frac{1}{q}}$, we can define the endpoint tent spaces at $\infty$ for $q> 1,\, 0\le \alpha<1$,
\begin{align*}
    T^\infty_{q,\alpha}=&\left\{ u \mid\|\mathcal{C}_{q,\alpha}(u)\|_\infty<\infty\right\},\\
    \mathbf{T}^\infty_{q,\alpha}=&\left\{ u \mid\left\|\mathcal{C}_{q,\alpha}\left(\tilde{\tilde{u}}\right)\right\|_\infty<\infty \right\},
\end{align*}
where $\tilde{\tilde{u}}(x,t)=\sup_{Q_r(x,t)}|u|$.
for $q=2$ we can abbreviate the subscript $q,\alpha$ as $\alpha$. If $\alpha=0$ then the subscript $\alpha$ can also be dropped. Note that tent spaces defined by different parameters $\gamma,\theta$ are equivalent in their norms.

When $\frac{n}{n+1}<p<1$ the tent space $T_2^p$ can be described as sums of atoms $a$, defined as $a\in T_2^2$ such that $\supp a\subset T_{Q_r(x_0,0)}$ and $\|a\|_{T_2^q}\le |Q_r|^{\frac{1}{q}-\frac{1}{p}}$ for $1<q<\infty$ while satisfying the square function bound
\begin{align*}
    \int_{T_Q}|a(x,t)|^2\frac{dxdt}{t}\le C|Q|^{1-\frac{2}{p}}.
\end{align*}

Note that a $\mathbf{T}^\infty$ function must be bounded by its $\mathbf{T}^\infty$ norm, thus $\|\tilde{A}(x,t)\|_\infty\le C\|\tilde{A}\|_{\mathbf{T}^\infty}$. 

On the duality of tent spaces, we have ${\left(T^p_q\right)}^\ast=T^{p^\prime}_{q^\prime}$ for $1\le p<\infty$, in the sense of action by $$\int_{\rnp_+} f(x,t)g(x,t)\frac{dxdt}{t}$$ with function $g\in T_p^q$, where $p^\prime=\frac{p}{p-1}$ is the Lebesgue conjugate exponent. If $\frac{n}{n+1}<p\le 1$ we have ${\left(T_p^q\right)}^\ast=T^{\infty}_{q^\prime,\alpha}$ where $\alpha=\frac{n}{p}-n$, i.e. $p=\frac{n}{n+\alpha}$. For $\tilde{T}_p^q$ the conclusion is similar. We also have product property for tent spaces, given by $T_p^\infty\cdot T_\infty^q\hookrightarrow T_p^q$ and $\mathbf{T}_p^\infty\cdot \tilde{T}_\infty^q\hookrightarrow T_p^q$.

The above definitions and properties of tent spaces are introduced and proved in \cite{DefinitionTentSpaces}.

After we introduce the tent spaces, it is time to propose the boundary value problems. The Neumann problem $(N)_p$, Regularity problem $(R)_p$ and Dirichlet problems $(D)_{p^\prime}$, $(D)_{\Lambda^\beta_\mathcal{L}}$ are defined by
\begin{align*}
     \begin{array}{cc}
         (N)_p\left\{\begin{aligned}
             &-\DIV(A\nabla u+Vu=0,\\&\partial_\nu u(\cdot,0)=g\in H_{\mathcal{L}}^p,\\&\left\|\tilN(\nabla_V u)\right\|_p<\infty,
         \end{aligned}\right. &  (R)_p\left\{\begin{aligned}
             &-\DIV(A\nabla u+Vu=0,\\&u(\cdot,0)=F\in H_V^{1,p},\\&\left\|\tilN(\nabla_V u)\right\|_p<\infty,
         \end{aligned}\right.\\
         (D)_{p^\prime}\left\{\begin{aligned}
             &-\DIV(A\nabla u)+Vu=0,\\& u(\cdot,0)=f\in L^{p^\prime},\\&\left\|\tilN( u)\right\|_{p^\prime}<\infty,
         \end{aligned}\right. &  (D)_{\Lambda^\beta_\mathcal{L}}\left\{\begin{aligned}
             &-\DIV(A\nabla u)+Vu=0,\\&u(\cdot,0)=f\in \Lambda^\beta_\mathcal{L},\\&\sup_{Q_r(x_0)}\int_0^r\fint_{Q_r(x_0)}\left|t\nabla_V u\right|^2 \frac{dxdt}{t}<\infty.
         \end{aligned}\right.
     \end{array}
 \end{align*}

\subsection{Properties of Solution}
We assign a quantity $\mathfrak{m}(Q)$ for each cube $Q$ in $\rn$ as
\begin{align*}
    \mathfrak{m}(Q)=\min\left\{ \frac{1}{r},\fint_{Q}V^\frac{1}{2} dx \right\},
\end{align*}
for cubes $Q$ in $\rnp$, we still write $\mathfrak{m}(Q)=\mathfrak{m}({Q^\prime})$ where $Q^\prime $ is the projection of $Q$ on $\rn\times\{0\}$. It is easy to notice that $\mathfrak{m}(Q_r(x))\le Cm_V(x)$ and $c_\lambda\mathfrak{m}(Q_r)\le \mathfrak{m}(Q_{\lambda r})\le C_{\lambda} \mathfrak{m}(Q_{r})$.

To handle with the translation of solution, we need the following variant of Caccioppoli's inequality, which can be summarized from the proofs of various propositions in Chapter \cite{XTangSchrodinger}.

\begin{lemma}If $\mathcal{L}u=0$ on $Q_{2r}(x,t)$, for any constant $a$ and parameter $0<\sigma<1$ we have
    \begin{align*}
        \fint_{Q_r} |\nabla_V u|^2 dxdt\le \frac{C}{\sigma ^2 r^2} \fint_{Q_{(1+\sigma )r}} |u-a|^2 dxdt+C\mathfrak{m}(Q_{(1+\sigma)r})|a|^2
    \end{align*}
\end{lemma}

\begin{lemma}\label{single layer caccioppoli lemma}If $A$ is $t$-independent and $\mathcal{L}u=0$ on $Q_{2r}(x,t)$, we have
    \begin{equation*}
        \fint_{Q_r(x)}\labs \nabla_V u(\xi,t)\rabs ^2 d\xi\le \frac{C}{r^2}\fint_{t-2r}^{t+2r}\fint_{Q_{2r}(x)}|u-a|^2d\xi d\tau+C\mathfrak{m}(Q_{2r})|a|^2.
    \end{equation*}
\end{lemma}

\begin{lemma}If $\mathcal{L}u=0$ on $Q_{2r}(x,t)$, we have
    \begin{align*}
        \sup_{Q_{r}} |u-a|^2\le \frac{C}{\sigma^2} \fint_{Q_{(1+\sigma )r}} |u-a|^2 dxdt+Cr^2\mathfrak{m}(Q_{(1+\sigma)r})|a|^2
    \end{align*}

\end{lemma}

We can deduce the following corollary from the lemmas above, by similar methods in Case 2 in the proof of \cite[Thm. 3.1]{XTangSchrodinger}.

\begin{corol}\label{single layer caccioppoli L1}If $\mathcal{L}u=0$ on $Q_{2r}(x,t)$, we have
    \begin{align*}
        \fint_{Q_r} |\nabla_V u|^2 dxdt\le \frac{C}{r^2}  \left( \fint_{Q_r}|u-a|dx dt \right)^2+C\mathfrak{m}(Q_{2r})|a|^2,
    \end{align*}
    if $A$ is $t$-independent we also have
    \begin{align*}
        \fint_{Q_r(x)}\labs \nabla_V u(\xi,t)\rabs ^2 d\xi\le \frac{C}{r^2}\left( \fint_{t-2r}^{t+2r}\fint_{Q_{2r}(x)}|u-a|d\xi d\tau \right)^2+C\mathfrak{m}(Q_{2r})|a|^2.
    \end{align*}
\end{corol}


\section{Estimates for $t$-Independent Coefficients}\label{squarefunctionestimate4}
In this section we assume the coefficient is independent of $t$, i.e. $A=A_0(x)$, to show some tent space estimates and $H^p$ estimates on slices, in order to study the perturbation based on the $t$-independent elliptic operator. 

We first specify our notation
\begin{align*}
    \calS \DIV_V F(x,t)\defeq-\int_{\rn} \nabla_V \Gamma(x,t|\xi,0) F(\xi )d\xi,
\end{align*}
note that if $F_{n+1}=0$ then $\calS \DIV_V F$ can be interpreted literally as the single layer potential of $\DIV_V F=\sum_{j=1}^n \partial_j F_j$. Only the term $\calS\partial_t F$ are not in accordance with its literal meaning, however if $A$ is independent of $t$ it is just equal to $\partial_t \calS F$.

\begin{theorem} Suppose $A$ is independent of $t$, then we have the square function estimate and Carleson estimate as follows.
    \begin{align}
        \int_{0}^\infty \int_{\rn}|t \nabla_V\mathcal{S}\DIV_V F|^2\frac{dxdt}{t}\le &C\|F\|_2^2,\label{square function estimate to be proved}
        \\\int_0^r\fint_{Q_r(x_0)}|t\nabla_{V}\mathcal{S}\DIV_V F|^2\frac{dxdt}{t}\le &C\|F\|^2_{\infty},\label{carleson estimate to be proved}\\
        \int_{\rn}\left(  \int_0^\infty\int_{|x-y|<\gamma t}|t\nabla_{V}\mathcal{S}\DIV_V f|^2\frac{dydt}{t^{n+1}}\right)^\frac{p}{2}{dx}\le &C\|f\|^p_{p},\label{square estimate L^p to be proved}
    \end{align}
    for $f,F$ defined on $\rn$ and $2\le p<\infty$, and
    \begin{align}
        \int_{\rn}\left(  \int_0^\infty\int_{|x-y|<\gamma t}|t\nabla_{V}\partial_t \mathcal{S} f|^2\frac{dydt}{t^{n+1}}\right)^\frac{p}{2}{dx}\le C\|f\|^p_{p},\label{square estimate partial t to be proved}
    \end{align}
    for $1<p<\infty$.
\end{theorem}

\begin{proof}
    By the expression of layer potentials in $L^2$, we have
    \begin{align*}
        \hat{A}\nabla_V\calS \DIV_V F=\brackets{BDe^{-tBD}\chi_+(BD)\begin{pmatrix}
            0\\F
        \end{pmatrix}}_\perp,
    \end{align*}
    where $\hat{A}$ is defined as an invertible $(n+1)\times (n+1)$ matrix derived from $A$, see \cite[pp. 34]{MorrisTurner}.

    Then by the square function estimate in \cite{MorrisTurner} we have
    \begin{align*}
        \int_0^\infty \int_{\rn}\left|t\hat{A}\nabla_V \calS \DIV_V F\right|\frac{dxdt}{t}
        \le C\int_0  ^\infty \left\|\phi(tBD)\right\|^2 \frac{dt}{t}  \|F\|_2^2
        \le C\|F\|_2^2 
    \end{align*}
where $\phi(z)=ze^{-z}\chi_{\Re z>0}$ is a bounded function on a bisectorial domain in $\cplx$. 
As $\hat{A}$ is a bounded invertible matrix, \rref{square function estimate to be proved} is proved.

Then we go on to prove \rref{carleson estimate to be proved}. We divide $F$ into $F(x)=F\chi_{Q_{4r}(x_0)}+\sum_{k=3}^\infty F\chi_{\Theta_{2^k r}(x_0,0)}\defeq F_2+\sum_{k=3}^\infty F_k$. The term $F_2$ can be handled easily by
\begin{align*}
    \int_0^r\fint_{Q_{r}(x_0)}|t\nabla_{V}\mathcal{S}\DIV_V F_2|^2\frac{dxdt}{t}\le \frac{1}{|Q_r(x_0)|}\int_0^\infty\int_{\rn}|t\nabla_{V}\mathcal{S}\DIV_V F_2|^2\frac{dxdt}{t}\le \|F\|_\infty^2.
\end{align*}
\begin{itemize}
    \item [Case 1.] $2^kr>\rho(x_0)\defeq \rho_0$.
    \begin{align*}
        \int_0^r\fint_{Q_r(x_0)}|t\nabla_{V}\mathcal{S}\DIV_V F_k|^2\frac{dxdt}{t}\le C\fint_{-r}^{2r}\fint_{Q_{2r}(x_0)}|\mathcal{S}\DIV_V F_k|^2{dxdt},
    \end{align*}
and by the pointwise estimate in $ Q_{2r}(x_0)$,
\begin{align*}
    |\mathcal{S}\DIV_V F_k(x,t)| =&\left|  \int_{\Theta_{2^k r}(x_0)}\nabla_V\Gamma(x,t|\xi,0)F(\xi)d\xi \right|\\
    \le &\|F\|_{\infty}\frac{(2^k r)^{n}}{(1+2^k r m_V(x_0))^N(2^k r)^{n}}
    \\\le &2^{-kN}r^{-N}\rho_0^N\|F\|_\infty.
\end{align*}

    \item [Case 2.]$2^k r\le \rho_0 $. By Caccioppoli's inequality with respect to the equation $\mathcal{L}(u-c_Q)=-Vc_Q$ we have
\begin{align*}
        &\int_0^r\fint_{Q_r(x_0)}|t\nabla_{V}\mathcal{S}\DIV_V F_k|^2\frac{dxdt}{t}
        \\\le &C\fint_{-r}^{2r}\fint_{Q_{2r}(x_0)}|\mathcal{S}\DIV_V F_k-c_Q|^2{dxdt}+C|c_Q|^2r^2\fint_{Q_{2r}(x_0)}Vdx,
    \end{align*}

    Let $c_Q=\calS \DIV_V F_k(x_0,0)$, then we have 
    \begin{align*}
        |\calS \DIV_V F_k-c_Q|\le& \left|\int_{\Theta_{2^k r}(x_0)}\nabla_{V,\xi}\left(\Gamma(x,t|\xi,0)-\Gamma(x_0,0|\xi,0)\right)F(\xi)d\xi\right|\\
        \le &C\|F\|_{\infty}2^{-k\alpha},
    \end{align*}
and
\begin{align*}
    |c_Q|^2r^2\fint_{Q_{2r}(x_0)}Vdx\le &C\left(rm_V(x_0)\right)^{2\delta_0}\left|\int_{\Theta_{2^k r}(x_0)}\nabla_{V,\xi}\Gamma(x_0,0|\xi,0)F(\xi)d\xi\right|^2\\\le&C\left(rm_V(x_0)\right)^{2\delta_0}\|F\|_{\infty}^2.
\end{align*}

\end{itemize}

To conclude the cases above, we have 
\begin{align*}
    &\int_0^r\fint_{Q_r(x_0)}\left|t\nabla_{V}\mathcal{S}\DIV_V \sum_{k=3}^\infty F_k\right|^2\frac{dxdt}{t}\\\le&
    C\|F\|_\infty^2\left(C+\chi_{4r\le \rho_0}\left(\frac{r}{\rho_0}\right)^{\delta_0}\left[\log_2\frac{\rho_0}{r}\right]+\left(\frac{r}{\rho_0}\right)^N\sum_{k=\left[\log_2\frac{\rho_0}{r}\right]+1}^\infty 2^{-kN}\right)^2\\
    \le& C\|F\|_\infty^2.
\end{align*}
Therefore \rref{square estimate L^p to be proved} is obtained by tent space interpolation.

Finally we prove \rref{square estimate partial t to be proved}, and all we need is to show that $ \|t\nabla_V \partial_t \mathcal{S}f\|_{T_2^1}\le C\|f\|_{H^1}$. The proof is similar to \cite[pp. 506]{SmallCarleson}.

\end{proof}

\begin{theorem}There exists $\varepsilon>0,\,0<\varepsilon^\prime<1$ such that for $1-\varepsilon^\prime<p<2+\varepsilon$ the following bound holds,
    \begin{align*}
        \|\nabla_V \mathcal{L}^{-1}\DIV_V f\|_{\tilde{T}^p_\infty}\le C\|f\|_{T_2^p}.
    \end{align*}\label{nabla L -1 div boundedness}
\end{theorem}

\begin{proof}
    First we consider the case $p=2$. Writing $u=\mathcal{L}^{-1}\DIV_V f$, it is sufficient to prove the following maximal inequality,
    \begin{align*}
        \tilN(\nabla_V u )(x)\le C \mathcal{M}\left(\mathcal{A}_2(f)^q\right)^\frac{1}{q}+C\mathcal{M}(\nabla _V u(\cdot,0))(x)
    \end{align*}
    for some $q<2$, since from \rref{square function estimate to be proved} we have $\left\|\nabla _V u(\cdot,0)\right\|_2\le C\|F\|_{T_2^2}$. Indeed, using dual argument, noticing the formula $\calS =\mathcal{L}^{-1}\textup{tr}^\ast$ we have 
    \begin{align*}
        \left| \int_{\rn} \nabla_V u(x,0)\phi(x)dx \right|=&\left| \int_{\rnp} F(x,t)\nabla_V \calS^\ast \DIV_V  \phi(x,t)dxdt \right|\\
        \le &\|F\|_{T_2^2}\|\nabla_V \mathcal{S}^\ast \DIV_V \phi\|_{T_2^2}\\
        \le &\|F\|_{T_2^2}\|\phi\|_{2}.
    \end{align*}

    For $x\in\rn$, choose a cube $Q_r\defeq Q_r(x^\prime,t^\prime)$ such that $r=\frac{t^\prime}{2}$ and $|x^\prime-x|<t^\prime$,
    We decompose $f$ into $f=f\chi_{Q_{16r}}+
    f\chi_{Q_{16r}^\complement}\defeq f_1+f_2$ and write $u=\mathcal{L}^{-1}\DIV_V f_1+\mathcal{L}^{-1}\DIV_V f_2\defeq u_1+u_2$.

    The term $\fint_{Q_r}|\nabla_V u_1|^2dxdt$ can be handled by the same methods with slight modification that the operator $ \nabla_V\mathcal{L}^{-1}\DIV_V: L^q\rightarrow L^q$ is bounded for some $q<2$ by Sneiberg extrapolation of $\mathcal{L}:\dot{W}^{1,q}_V\rightarrow \dot{W}^{-1,q}_V$(see for example \cite{SneibergExtrapolation,SneibergExtrapolationOriginal}
    ), to reach 
    \begin{align*}
        \fint_{Q_r}|\nabla_V u_1|^2d\xi d\tau\le \mathcal{M}(\mathcal{A}_2(f)^q)^\frac{1}{q}(x).
    \end{align*}

    For $f_2$, by similar methods in \cite{SmallCarleson}, choosing $c_Q=\Avg{Q_{2r}}{u_2(\cdot,0)}$ we have
    \begin{align*}
        &C\fint_{Q_r}|\nabla_V u_2|^2d\xi d\tau\\\le& \left( \fint_{Q_{2r}}|  u_2-c_Q|d\xi d\tau \right)^{2} +C\mathfrak{m}(Q_{2r})^2 |c_Q|^2
        \\\le& C\left( \fint_{Q_{2r}}|  u_2-u_2(\xi,0)|d\xi d\tau \right)^{2}+C\left( \fint_{Q_{2r}}|  u_2(\xi,0)-c_Q|d\xi \right)^{2}+C\left( \fint_{Q_{2r}}|  \nabla_V u_2|d\xi \right)^{2}
        \\\le & C\left( \fint_{Q_{2r}}\int_{0}^{cr}|\partial_t u_2(\xi,\tau^\prime)|d\tau^\prime d\xi d\tau \right)^{2}+C\left( \fint_{Q_{2r}}|  \nabla_V u_2|d\xi \right)^{2}\\
        \le &C\mathcal{M}(\mathcal{A}_2(F)^q)^\frac{1}{q}+C\mathcal{M}(\nabla_V u(\cdot,0))+C\mathcal{M}(\nabla_V u_1(\cdot,0) )\\
        \le & C\mathcal{M}(\mathcal{A}_2(F)^q)^\frac{1}{q}+C\mathcal{M}(\nabla_V u(\cdot,0)),
    \end{align*}
    since the reverse H\"older inequlaity $\left( \fint_{Q_{r}}|\nabla_V u|^{2+\varepsilon}dxdt \right)^\frac{1}{2+\varepsilon}\le C \left( \fint_{Q_{2r}}|\nabla_V u|^2 dxdt \right)^\frac{1}{2}$ holds for some $\varepsilon>0$ uniformly in $Q$, see \cite{MorrisTurner}. In the last step we used \rref{carleson estimate to be proved} to get $\mathcal{M}(\nabla_V u_1(\cdot,0) )(x)\le C\mathcal{M}(\mathcal{A}_2(F))(x)$, following a dual argument in \cite[pp.511]{SmallCarleson}.

        

    Secondly we focus on $\frac{n}{n+1} <p\le 1$. Suppose $a$ is an atom in $T_2^p$, supported in $ T_Q$ where $Q=Q_{r_0}(x_0)$, satisfying $\|a\|_{T_2^q}\le |Q|^{\frac{1}{q}-\frac{1}{p}}$ and $\int_{T_Q}|a|^2\frac{dxdt}{t}\le C|Q|^{1-\frac{2}{p}} $. Denote $u=\mathcal{L}^{-1}\DIV_V a$, we have
    \begin{align*}
        \int_{Q_{16r_0}(x_0)}\tilN (\nabla_V u)^p dx\le\left\|\tilN (\nabla_V u)\right\|_2^p \le C |Q_{r_0}|^{\frac{p}{2}-1}. 
    \end{align*}

    It suffices to prove the molecular estimate for $\tilN (\nabla_V u)$, namely
    \begin{align}\label{molecular estimate 2}
        \int_{\Theta_{2^k r_0}(x_0)}\tilN (\nabla_V u)^p dx\le C 2^{-\eta k}|\Theta_{2^k r_0}|^{\frac{p}{2}-1}
    \end{align}
    for some $\eta >0$.

    Define the truncated maximal function near the boundary and far from the boundary respectively as
    \begin{align*}
        \tilN_{1}(v)(x)=&\sup_{\underset{0<t^\prime<|x-x_0|}{|x^\prime-x|<\gamma t^\prime}}\left( \fint_{Q_{\theta t^\prime}(x^\prime ,t^\prime)} |v|^2\right)^{\frac{1}{2}},\\
        \tilN_{2}(v)(x)=&\sup_{\underset{t^\prime\ge |x-x_0|}{|x^\prime-x|<\gamma t^\prime}}\left( \fint_{Q_{\theta t^\prime}(x^\prime ,t^\prime)} |v|^2\right)^{\frac{1}{2}},
    \end{align*}
then we only need to prove the molecular estimate for $\tilN_i(\nabla_V u)$ respectively.

    Set $R=|x-x_0|+|t|\sim 2^k r_0$, we have
    \begin{align*}
            |u(x,t)|=&\left| \int_{\rnp_+}\nabla_{V,(\xi,\tau)}\Gamma(x,t|\xi,\tau)a(\xi,\tau)d\xi d\tau \right|\\
            \le& \left( \int _{T_Q}\tau\left|\nabla_{V,(\xi,\tau)}\Gamma(x,t|\xi,\tau)\right|^2 d\xi d\tau \right)^\frac{1}{2}\left( \int_{T_Q}|a(\xi,\tau)|^2\frac{d\xi d\tau}{\tau} \right)^\frac{1}{2}
        \end{align*}

        To obtain an appropriate decay estimate for $u$ as $|(x,t)|\rightarrow\infty$, we analyze two cases with respect to $r$ as usual. 
    \begin{itemize}
        \item [Case 1.] $r_0\le \rho(x_0)\defeq\rho_0$. In this case we can give the following estimate for $|u(x,t)|$ for $(x,t)$ far from $(x_0,0)$.        
        \begin{align*}
            &|u(x,t)|\\\le & Cr_0^{\frac{n-1}{2}-\frac{n}{p}+\frac{n+1}{2}}\left( \fint_{T_Q}|\Gamma(x,t|\xi,\tau)-\Gamma(x,t|x_0,0)|^2 d\xi d\tau +r_0^2\mathfrak{m}(Q_{r_0})^2|\Gamma(x,t|x_0,0)|^2\right)^\frac{1}{2}\\
            \le & Cr_0^{\frac{n-1}{2}-\frac{n}{p}+\frac{n+1}{2}}\left( \frac{r_0^{2\alpha}}{R^{2n-2+2\alpha}}+\frac{\left( \frac{r_0}{\rho_0} \right)^{\delta_0}}{\left( 1+\frac{r_0}{\rho_0}2^k \right)^{\delta_0}R^{2n-2}} \right)^\frac{1}{2}\\
            \le & \frac{Cr_0^{1-\frac{n}{p}}}{2^{(n-1+\delta)k}}
        \end{align*}
        where $\delta=\min\left\{ \alpha,\frac{\delta_0}{2} \right\}$.
        \item [Case 2.] $r_0>\rho_0$. We have        
        \begin{align*}
            |u(x,t)|\le & r_0^{\frac{n-1}{2}-\frac{n}{p}} \left( \int_{T_Q}|\Gamma(x,t|\xi,\tau)|^2d\xi d\tau \right)^\frac{1}{2}\\ 
            \le & \frac{Cr_0^{\frac{n-1}{2}-\frac{n}{p}+\frac{n+1}{2}}}{(1+2^k r_0m_V(x_0))^N R^{n-1}}\\
            \le & \frac{Cr_0^{1-\frac{n}{p}}}{2^{(n-1+N)k}}.
        \end{align*}
    \end{itemize}

    Considering $\tilN_2(\nabla_V u)$, set a Whitney cube $Q_r=Q_r(x^\prime,t^\prime)$ such that $|x^\prime-x|<t^\prime$ and $ t^\prime>|x-x_0|$, we have $r\ge C 2^k r_0$. Then by Caccioppoli's inequality we have
    \begin{align*}
        \left( \fint_{Q_{r}} |\nabla_V u|^2 dxdt\right)^\frac{1}{2}\le& \frac{C}{2^k r_0}\left( \fint_{Q_{2r}}|u|^2 dxdt \right)^\frac{1}{2}\\
        \le &\frac{C}{2^{(n+\delta)k}r_0^{\frac{n}{p}}}.
    \end{align*}

     For $\tilN_1(\nabla_V u)$, let the cube $Q_r=Q_r(x^\prime,t^\prime)$ such that $|x^\prime-x|<t^\prime$ and $ 0<t^\prime<|x-x_0|$,
    \begin{align*}
        \left( \fint_{Q_r} |\nabla_V u|^2 dxdt\right)^\frac{1}{2}\le &\frac{C}{t^\prime}\fint_{Q_{2r}}|u-u(x,0)| dxdt +\frac{C}{t^\prime} \fint_{Q_{2r}}|u(x,0)-c_Q| dx \\&+\frac{C}{t^\prime}\mathfrak{m}(Q_{2r})|c_Q|\\
        \le & C\fint_{Q_{2r}}\sup_{0<\tau<2r}|\partial_t u(x,\tau)| dx +C\fint_{Q_{2r}}|\nabla_V u(x,0)| dx \\
        \le &C\sup_{Q_{\frac{R}{2}}(x)}|\partial_t u|+C\mathcal{M}(\nabla_V u)(x)\\
        \le & \frac{C}{2^{(n+\delta)k}r_0^{\frac{n}{p}}}+C\mathcal{M}(\nabla_V u)(x),
    \end{align*}
    by taking $c_Q=\Avg{Q_{2r}}u(\cdot,0)$.

    Hence we have
    \begin{align*}
       & \int_{\Theta_{2^k r_0}(x_0)}\tilN (\nabla_V u)^2 dx\\\le& C 2^{-2\left( n+\delta-\frac{n}{p} \right)k}(2^k r_0)^{n-\frac{2n}{p}}+(2^k r_0)^n\fint_{\Theta_{2^k r_0}(x_0)} |\nabla_V u(x,0)|^2 dx \\
        \le &C2^{-2\left( n+\delta-\frac{n}{p} \right)k}(2^k r_0)^{n-\frac{2n}{p}}+C(2^kr_0)^{n-2}\fint_{\tilde{\Theta}_{2^k r_0}(x_0,0)} | u(x,t)|^2 dx dt\\
        \le & C 2^{-2\left( n+\delta-\frac{n}{p} \right)k}(2^k r_0)^{n-\frac{2n}{p}}.
    \end{align*}

    Lastly we prove the inequality for $2<p<2+\varepsilon$. Pick a $Q=Q_r(x^\prime)$ and write $f=f\chi_{Q_{4r}}+f\chi_{Q_{4r}^\complement}\defeq  f_1+f_2$, $u=\mathcal{L}^{-1}f_1+\mathcal{L}^{-1}f_2\defeq u_1+u_2$ as in the $p=2$ case. It suffices to prove that 
    \begin{align}
        \fint_{Q_r} |\nabla_V u(x,0)|^2dx \le& C \brackets{\fint_{Q_{4r}}|\nabla_V u(x,0)|dx}^2+ C\fint_{Q_{4r}}\mathcal{C}(F)(x)^2 dx\nonumber\\&+C\left( \fint_{Q_{4r}}\sup_{|\tau|<cr} |\partial_t u_2(x,\tau)|dx \right)^2, \label{to prove maximal function}
    \end{align}
    as $\sup_{|\tau|<cr} |\partial_t u_2(x,\tau)|$ in the last term can be controlled by $\mathcal{M}(\mathcal{A}_2(f)^q)^\frac{2}{q}(x)+|\partial_t u_1(x,0)|+|\partial_t u(x,0)|$, and $\|\partial_t u(x,0)\|_p\le \|f\|_{T_2^p}$ for $1<p<\infty$ is demonstrated by invoking dual argument and \rref{square estimate partial t to be proved}.
    
    For $u_1$ we have
    \begin{align*}
        \fint_{Q_r} |\nabla_V u_1(x,0)|^2dx \le& C \brackets{\fint_{Q_{4r}}|\nabla_V u_1(x,0)|dx}^2+ C\fint_{Q_{4r}}\mathcal{C}(F)(x)^2 dx\\\le& C\|f_1\|_{T_2^2}^2\le C\mathcal{C}(f)^2. 
    \end{align*}

    By Corollary \ref{single layer caccioppoli L1}, taking $c_Q=\Avg{Q_{2r}(x^\prime)}u_2(\cdot,0)$ we have
    \begin{align*}
        &\fint_{Q_r} |\nabla_V u_2(x,0)|^2dx\\\le&C \left( \fint_{Q_{2r}(x^\prime,0)}|u_2(x,t)-u_2(x,0)|dxdt \right)^{2}+C\left( \fint_{Q_{2r}(x^\prime)}|u_2(x,0)-c_Q|dx \right)^{2}+C\mathfrak{m}(Q_{2r})|c_Q|^2
        \\\le & C\left( \fint_{Q_{2r}}\sup_{|\tau|<cr}|\partial_t u_2(x,\tau)| dx  \right)^{2}+C\left( \fint_{Q_{2r}}|  \nabla_V u_2|d\xi \right)^{2}
        \\\le & C\mathcal{M}(\mathcal{A}_2(f)^q)^\frac{2}{q}+C\left( \fint_{Q_{2r}}|  \nabla_V u|d\xi \right)^{2}+C\left( \fint_{Q_{2r}}|  \nabla_V u_1|d\xi \right)^{2},
    \end{align*}
    and \rref{to prove maximal function} follows.
\end{proof}

\begin{corol}\label{Hp on slices}There exists a $0<\delta<1$ and $\varepsilon>0$ such that $\frac{n}{n+\delta}<p\le 2+\varepsilon$ we have
    \begin{align*}
        \left\|\nabla_{x}\mathcal{L}^{-1}\DIV_V F(\cdot,0)\right\|_{H^p}\le&\|F\|_{T_2^p},\\
        \left\|\partial_\nu\mathcal{L}^{-1}\DIV_V F(\cdot,0)\right\|_{H^p_\mathcal{L}}\le&\|F\|_{T_2^p},\\
        \left\|V^\frac{1}{2}\mathcal{L}^{-1}\DIV_V F(\cdot,0)\right\|_{p}\le&\|F\|_{T_2^p}.
    \end{align*}
\end{corol}
\begin{proof}
    For $p>1$ we consider $F$ compactly supported on $\rnp_+$, whose boundary value and derivatives are well-defined. Then by \cite[Thm. 5.3]{XTangSchrodinger} it is easily seen that $\|\nabla_{V}\mathcal{L}^{-1}\DIV_V F\|_{p}\le \|\nabla_V \mathcal{L}^{-1}\DIV_V F\|_{\tilde{T}_\infty^p}$.

    For $p\le 1$, we only need to consider $F=a$ being an atom compactly supported in the Carleson box $T_Q$ of a cube $Q=Q_r(x_0)$. From the procedure of proving Theorem \ref{nabla L -1 div boundedness} we can see that $\nabla_V \mathcal{L}^{-1}\DIV_V a $ satisfies molecular estimate. Since $\nabla_x \mathcal{L}^{-1}\DIV_V a $ has mean value $0$, we only need to control $\|\partial_\nu\mathcal{L}^{-1}\DIV_V a (x,0)\|_{H^p_\mathcal{L}}$.
    \begin{align*}
       & \varphi_t\ast\partial_\nu u(x)\\=& \int_{\rn} \left( A(\xi,\tau)\nabla u(\xi,\tau)\nabla\Phi_t(x-\xi,\tau)+V(\xi)u(\xi,\tau)\Phi_t(x-\xi,\tau)\right.
       \\& +\left.a(\xi,\tau)\nabla\Phi_t(x-\xi,\tau) +V^\frac{1}{2}(\xi)a(\xi,\tau)\Phi_t(\xi,\tau)\right)d\xi d\tau \\
       \defeq& I_1 +I_2+I_3+I_4.
    \end{align*}

    The terms $I_1, I_2$ can be handled by the same method in (41) and (42) on \cite[pp. 37]{XTangSchrodinger}, to get
    \begin{align*}
        |I_1|\le &C\brackets{\mathcal{M}\brackets{\tilN (\nabla_V u)^{p-\epsilon}}(x)}^\frac{1}{p-\epsilon},\\
        |I_2|\le &C\brackets{ \mathcal{M}\brackets{\tilN\left(\nabla_V u\right)^{\frac{2q}{2q-1}\frac{n}{n+1}}}(x)}^{\brackets{1-\frac{1}{2q}}\brackets{1+\frac{1}{n}}}
    \end{align*}
    for some small enough $\epsilon>0$. Thus by maximal function inequality and Theorem \ref{nabla L -1 div boundedness} we have
    \begin{align*}
        \int_{\rn}\left( |I_1|+|I_2| \right)^p dx\le \left\|\tilN\left( \nabla_V u \right)\right\|_{p}^p \le C \|\nabla_V u\|_{\tilde{T}_\infty^p}^p\le C
    \end{align*}
    for $\frac{2q}{2q-1}\frac{n}{n+1}< p\le 1$.
    
    Next we focus on $I_3$ and $I_4$. For $|x-x_0|>2r$, suppose $|x-x_0|\sim 2^k r$, then we have
    \begin{align*}
        |I_3|\le \frac{C}{t^{n+1}} \left( \int_{T_Q}|a|^2\frac{d\xi d\tau}{\tau} \right)^\frac{1}{2}\left( \int_{Q_{t}(x,0)\cap T_Q}\tau d\xi d\tau \right)^\frac{1}{2}\le \frac{C}{2^{(n+1)k}r^\frac{n}{p}},
    \end{align*}
    and for $I_4$, thanks to the $t$-independence of $V$, we have
    \begin{align*}
        |I_4|\le& \frac{C}{t^n}\left( \int_{Q_t(x,0)\cap T_Q} \tau V(\xi )d\xi d\tau\right)^\frac{1}{2}\left( \int_{T_Q}|a|^2\frac{d\xi d\tau}{\tau} \right)^\frac{1}{2}\\
        \le & \frac{Cr^{1+\frac{n}{2}-\frac{n}{p}}}{t^n}\left( \int_{Q_t(x)\cap Q_r(x_0)} V^q(\xi) d\xi\right)^\frac{1}{2q}\left( \int_{Q_r(x_0)}d\xi \right)^{\frac{1}{2}-\frac{1}{2q}}\\
        \le & \frac{C r^{n+1-\frac{n}{2q}}}{t^{n+1-\frac{n}{2q}}r^{\frac{n}{p}}}\left( t^2\fint_{Q_{t}(x)}Vd\xi \right)^\frac{1}{2}\chi_{t>c2^kr}\\
        \le & \frac{C}{2^{\left( n+1-\frac{n}{2q} \right)k}r^{\frac{n}{p}}}
    \end{align*}
    for $0<t<\rho(x)$. Thus taking $\delta=\min\left\{ \alpha, 1-\frac{n}{2q}, 1-\frac{n+1}{2q} \right\}=\min\left\{ \alpha, 1-\frac{n+1}{2q} \right\}$ we get 
    \begin{align*}
        \int_{Q_{2r}(x_0)^\complement} \sup_{0<t<\rho(x)}|\varphi_t\ast \partial_\nu u|^p dx\le C,
    \end{align*} 
    together with
    \begin{align*}
        \int_{Q_{2r}(x_0)} \sup_{0<t<\rho(x)}|\varphi_t\ast \partial_\nu u|^p dx\le & C\left( \int_{Q_{2r}(x_0)} \mathcal{M}( \partial_\nu u(\cdot,0))^2 dx \right)^{\frac{p}{2}}r^{n\left( 1-\frac{p}{2} \right)}\\
        \le& C\|\nabla_V \mathcal{L}^{-1}\DIV_V a\|_{\tilde{T}^2_\infty}^pr^{n\left( 1-\frac{p}{2} \right)}\\\le& C\|a\|_{T_2^2}^pr^{n\left( 1-\frac{p}{2} \right)}\le C
    \end{align*}
    we finish the proof.


\end{proof}

\begin{corol}\label{square function carleson t independent}There exists a $0<\delta<1$ and $\varepsilon>0$ such that for $0\le \beta<\delta$ and $1<p<2+\varepsilon$ we have 
    \begin{align*}
         \int_{\rn}\left(\int_{|y-x|<\gamma t}|t\nabla_V \calS \DIV_V F|^2\frac{dydt}{t^{n+1}}\right)^{\frac{p^\prime}{2}}dx\le& C\|F\|_{p^\prime}^{p^\prime},\\
        \sup_{Q}\frac{1}{|Q|^{1+\frac{2\beta}{n}}}\int_{T_Q}|t\nabla_V \calS \DIV F|^2\frac{dxdt}{t}\le& C\|F\|_{\Lambda^\beta}^2,\\
        \sup_{Q}\frac{1}{|Q|^{1+\frac{2\beta}{n}}}\int_{T_Q}|t\nabla_V \calS  f|^2\frac{dxdt}{t}\le& C\|f\|_{\frac{n}{1-\beta}}^2,\\
        \sup_{Q}\frac{1}{|Q|^{1+\frac{2\beta}{n}}}\int_{T_Q}|t\nabla_V \mathcal{D} f|^2\frac{dxdt}{t}\le& C\|f\|_{\Lambda^\beta_\mathcal{L}}^2.
    \end{align*}
\end{corol}
\begin{proof}
    We prove these inequalities by duality. First if $1<p<2+\varepsilon$, by the properties of layer potentials, by Corollary \ref{Hp on slices} we have have
    \begin{align*}
        \left\|t\nabla_V\mathcal{S} \DIV_V f\right\|_{T^{p^\prime}_2}=&\sup_{\|G\|_{T_2^p}=1} \left|\int_{0}^\infty \int_{\rn}\nabla_V\mathcal{S}\DIV_V f (x,t)G(x,t)dxdt \right|\nonumber\\
        \le&\sup_{\|G\|_{T_2^p}=1} \left| \int_{\rn} f(x) \nabla_V{\mathcal{L}^{\ast}}^{-1}\DIV_V G(x,0)dx \right|\\
        \le &\sup_{\|G\|_{T_2^p}=1}\|f\|_{p^\prime}\left\|\nabla_V{\mathcal{L}^{\ast}}^{-1}\DIV_V G(\cdot,0)\right\|_{p}\\
        \le& C\|f\|_{p^\prime}.
    \end{align*}
    
    If $\frac{n}{n+1}<p<1$, by the formula $\mathcal{S}f=\mathcal{L}^{-1}\textup{tr}|_{t=0}^\ast f$, we have
    \begin{align}
        \left\|t\nabla_V\mathcal{S} f\right\|_{T^\infty_{2,\beta}}=&\sup_{\|G\|_{T_2^p}=1} \left|\int_{0}^\infty \int_{\rn}\nabla_V\mathcal{S} f (x,t)G(x,t)dxdt \right|\nonumber\\
        \le&\sup_{\|G\|_{T_2^p}=1} \left| \int_{\rn} f(x) {\mathcal{L}^{\ast}}^{-1}\DIV_V G(x,0)dx \right|,\label{duality 111}
    \end{align}
where $p=\frac{n}{n+\beta}$. By Corollary \ref{Hp on slices} we have
\begin{align*}
    \left\| {\mathcal{L}^{\ast}}^{-1}\DIV_V G(x,0)\right\|_{\frac{n}{n-1+\beta}}\le \left\|\nabla_x {\mathcal{L}^{\ast}}^{-1}\DIV_V G(x,0)\right\|_{H^p}\le C\|G\|_{T^p_2},
\end{align*}
thus we have 
\begin{align*}
    \|t\nabla_V\mathcal{S} f\|_{T^\infty_{2,\beta}}\le C\|f\|_{\frac{n}{1-\beta}},
\end{align*}
and by setting $f=\DIV F$ in \rref{duality 111}, using Corollary \ref{Hp on slices} we have 
\begin{align*}
    \|t\nabla_V\mathcal{S} \DIV F\|_{T^\infty_{2,\beta}}\le C\|F\|_{\Lambda^\beta_\mathcal{L}}.
\end{align*}

Similarly, for the double layer potential we have
\begin{align*}
        \|t\nabla\mathcal{D} f\|_{T^\infty_{2,\beta}}\le&\sup_{\|G\|_{T_2^p}=1} \left| \int_{\rn} f(x)\partial_{\nu^\ast} {\mathcal{L}^{\ast}}^{-1}\DIV G(x,0)dx \right|\le \|f\|_{\Lambda_\mathcal{L}^\beta}.
    \end{align*}

\end{proof}

\begin{remark}
    According to the results in \cite[Thm. 5.1]{XTangSchrodinger}, by duality we know that $\frac{I}{2}-\mathcal{K}:L^{p^\prime}\rightarrow L^{p^\prime}$ and $\frac{I}{2}-\mathcal{K}:\Lambda^\beta_\mathcal{L}\rightarrow \Lambda^\beta_\mathcal{L}$ are invertible, then by the corollary above we know that $(D)_{p^\prime}$ and $(D)_{\Lambda_\mathcal{L}^\beta}$ are respectively solvable for $L^{p^\prime}$ and $\Lambda_\mathcal{L}^\beta$ data for sufficiently small $L^\infty$ perturbed coefficient matrix from block form (assuming the DG-N-M bounds) or real symmetric matrix.
\end{remark}

\begin{theorem}There exists an $\varepsilon>0$ such that for every $1<p<2+\varepsilon$ we have
    \begin{align*}
        \lnorm \nabla_V \mathcal{L}^{-1}\frac{1}{t}\cdot f\rnorm_{\tilde{T}^p_{\infty}}\le C\|f\|_{\tilde{T}^p_1}
    \end{align*}
\end{theorem}

\begin{proof}
    Let $f\in \tilde{T}_1^p$ and $u=\mathcal{L}^{-1}\frac{f}{t}$. Set a Whitney cube $Q_r=Q_r(x^\prime,t^\prime)$ for given $|x^\prime-x|<t^\prime$ and $r=\theta t^\prime$.  We divide $f$ into $f=f\chi_{Q_{16r}}+f\chi_{Q_{16r}^\complement}\defeq f_1+f_2$ and $u=u_1+u_2$ corresponding to them.
    
    Using the same argument as in \cite[Prop. 5.1]{SmallCarleson}, we can get 
    \begin{align*}
        \fint_{Q_r}|\nabla_Vu_1|^2 d\xi d\tau\le C \tilde{\mathcal{C}}_1(f)(x)^2,
    \end{align*}
    as $\nabla_V\mathcal{L}^{-1}: L^{\frac{2n+2}{n+3}}(\rnp)\rightarrow L^2(\rnp)$ still follows, since its dual operator $${\mathcal{L}^\ast}^{-1}\DIV_V: L^2(\rnp)\rightarrow W^{1,2}_V(\rnp)\hookrightarrow L^{\frac{2n+2}{n-1}}(\rnp).$$

    Then we consider the total derivative of $u_2$. Taking $c_Q=\Avg{Q_{2r}}u_2(\cdot,0)$ we have
    \begin{align*}
        &C\fint_{Q_r}|\nabla_V u_2|^2d\xi d\tau
        \\\le& C\left( \fint_{Q_{2r}}|  u_2-u_2(\xi,0)|d\xi d\tau \right)^{2}+C\left( \fint_{Q_{2r}}|  u_2(\xi,0)-c_Q|d\xi \right)^{2}+C\left( \fint_{Q_{2r}}|  \nabla_V u_2|d\xi \right)^{2}
        \\\le & C\left( \fint_{Q_{2r}}\int_{0}^{cr}|\partial_t u_2(\xi,\tau^\prime)|d\tau^\prime d\xi d\tau \right)^{2}+C\left( \fint_{Q_{2r}}|  \nabla_V u_2|d\xi \right)^{2}\\
        \le &C\tilde{\mathcal{C}_1}(f)(x)^2+C\mathcal{M}(\nabla_V u(\cdot,0))+C\mathcal{M}(\nabla_V u_1(\cdot,0) ),
    \end{align*}
    for $A$ independent of $t$ we have $\|\mathcal{D}f\|_{\tilde{T}^{p^\prime}_\infty}\le \|f\|_{p^\prime}$, thus we have
    \begin{align*}
        \mathcal{M}(\nabla_V u_1(\cdot,0) )(x)\le C\mathcal{M}\left(\tilde{\mathcal{A}}_1 (f)^{p-\epsilon}(x)\right)^\frac{1}{p-\epsilon}
    \end{align*}
    where $0<\epsilon<p-1$, and 
    \begin{align*}
        \|\mathcal{M}(\nabla_V u(\cdot,0))\|_p\le \|f\|_{\tilde{T}^p_1},
    \end{align*}
    as a consequence of the dual of \cite[Thm. 3.3, 3.4]{XTangSchrodinger} via a dual argument, hence the proof finishes.
\end{proof}

\section{The Perturbed Case}\label{tentspaceestimate4}
In this section we discuss properties of the layer potential operators with Carleson perturbation, namely $A(x,t)=A_0(x)+\epsilon_0\tilde{A}(x,t)$ with $\|\tilde{A}\|_C\le 1$. Denoting $\mathcal{L}_0 u=-\DIV(A\nabla u) +V u$, by simple calculation we have the identity
\begin{align}
    \mathcal{L}^{-1}=\mathcal{L}_0^{-1}-\mathcal{L}_0^{-1}\DIV(A-A_0)\nabla \mathcal{L}^{-1}.\label{inverse identity}
\end{align} 

\begin{theorem}\label{nabla L -1 div tent space t dependent}There exists a $0<\delta<1$ and $\varepsilon>0$ such that $\frac{n}{n+\delta}<p< 2+\varepsilon$ we have
    \begin{align*}
        \|\nabla_V \mathcal{L}^{-1}\DIV_V f\|_{\tilde{T}^p_\infty}\le& C\|f\|_{T_2^p}, \\
        \lnorm \nabla_V \mathcal{L}^{-1}\frac{1}{t}\cdot f\rnorm_{\tilde{T}^p_{\infty}}\le& C\|f\|_{\tilde{T}^p_1}\ (p>1),\\
        \left\|\nabla_{x}\mathcal{L}^{-1}\DIV_V F(\cdot,0)\right\|_{H^p}\le&\|F\|_{T_2^p},\\
        \left\|\partial_\nu\mathcal{L}^{-1}\DIV_V F(\cdot,0)\right\|_{H^p_\mathcal{L}}\le&\|F\|_{T_2^p},\\
        \left\|V^\frac{1}{2}\mathcal{L}^{-1}\DIV_V F(\cdot,0)\right\|_{p}\le&\|F\|_{T_2^p}.
    \end{align*}
\end{theorem}

\begin{proof}
    We need to consider $\|\nabla_V (\mathcal{L}^{-1}-\mathcal{L}_0^{-1})\DIV_V f\|_{\tilde{T}^p_\infty}$ for compactly supported smooth $f$. By \rref{inverse identity} we have 
    \begin{align*}
        \nabla_V (\mathcal{L}^{-1}-\mathcal{L}_0^{-1})\DIV_V f=&\nabla_V\mathcal{L}_0^{-1}\DIV(A_0-A)\nabla \mathcal{L}^{-1}\DIV_V f,
        \\
        \|\nabla_V (\mathcal{L}^{-1}-\mathcal{L}_0^{-1})\DIV_V f\|_{\tilde{T}_\infty^p}\le &\|(A_0-A)\nabla \mathcal{L}^{-1}\DIV_V f\|_{T_2^p}\\\le&\|A_0-A\|_{\mathbf{T}^\infty_2}\|\nabla_V \mathcal{L}^{-1}\DIV_V f\| _{\tilde{T}_\infty^p},
    \end{align*}
    thus 
    \begin{align*}
        \|\nabla_V \mathcal{L}^{-1}\DIV_V f\|_{\tilde{T}^p_\infty}\le C\|f\|_{T_2^p}+\epsilon_0\|\nabla_V \mathcal{L}^{-1}\DIV_V f\| _{\tilde{T}_\infty^p},
    \end{align*}
    by taking $\epsilon_0$ sufficiently small the desired estimate holds, since $ \|\nabla_V \mathcal{L}^{-1}\DIV_V f\| _{\tilde{T}_\infty^p}$ is finite, by Lemma \ref{finiteness 1} below.

    For $\lnorm \nabla_V \mathcal{L}^{-1}\frac{1}{t}\cdot f\rnorm_{\tilde{T}^p_{\infty}}$ the proof is similar.
    
    Considering compactly supported $F$ or atom $a$, the boundary traces for $\nabla_V \mathcal{L}^{-1}\DIV_V F$ are well-defined, and we can argue similarly to Corollary \ref{Hp on slices} to get the desired estimates.
\end{proof}

Now we deal with some endpoint estimates on the layer potential operators.

\begin{theorem}\label{perturbed single layer potential}There exists a $0<\delta<1$ and $\varepsilon>0$ such that $\frac{n}{n+\delta}<p\le 2+\varepsilon$ we have
    \begin{align}
        \lnorm\tilN (\nabla _V \calS f)\rnorm_{p}\le & C\|f\|_{H^p_\mathcal{L}},\label{maximal S HpL}\\
        \left\|\nabla_{x}\calS f(\cdot,0)\right\|_{H^p}\le& C\|f\|_{H^p_\mathcal{L}},\\
        \left\|\partial_\nu\calS f(\cdot,0)\right\|_{H^p_\mathcal{L}}\le& C\|f\|_{H^p_\mathcal{L}},\\
        \left\|V^\frac{1}{2}\calS f(\cdot,0)\right\|_{p}\le& C\|f\|_{H^p_\mathcal{L}}.
    \end{align}
\end{theorem}
\begin{proof}
    By the formula \rref{inverse identity} we know that
    \begin{align*}
        \|\nabla_V (\calS-\calS_0) f\|_{\tilde{T}_\infty^p}=&\|\nabla_V \mathcal{L}^{-1}\DIV (A-A_0)\nabla \mathcal{S}_0 f\|_{\tilde{T}_\infty^p}\\
        \le &\epsilon_0\|\nabla_V \calS_0 f\|_{\tilde{T}_\infty^p},
    \end{align*}
    thus is controlled by $\|f\|_{H^p_\mathcal{L}}$.

    Now we look at the $H^p$ norms at the boundary.
    \begin{align*}
        &\varphi_t\ast \partial_\nu (\calS-\calS _0)f(x)\\
        =&\int_{\rnp_+}A(\xi,\tau)\nabla\left( \calS-\calS_0 \right)f(\xi,\tau)\nabla\Phi(\xi,\tau) d\xi d\tau\\&+\int_{\rnp_+} \left( A(\xi,\tau)-A_0(\xi) \right)\nabla \calS _0 f(\xi,\tau) \nabla\Phi(\xi,\tau)d\xi d\tau\\
        &+\int_{\rnp_+}V(\xi)\left( \calS-\calS_0 \right)f(\xi,\tau)\Phi_t(\xi,\tau)d\xi d\tau\\
        \defeq & I_1+I_2+I_3.
    \end{align*}

    Similar to \cite[Prop. 7.21(i)]{SmallCarleson}, we can control $|I_1|+|I_2|$ by
    \begin{align*}
        |I_1|\le &C\left( \fint_{Q_{ct}(x)}\left( \tilN(\nabla\mathcal{L}^{-1}\DIV (A-A_0)\nabla\calS _0 f) \right) ^{\frac{n}{n+1}}d\xi\right)^{\frac{n+1}{n}},\\
        |I_2|\le & {C\epsilon_0}\left( \fint_{Q_{ct}(x)}\left( \tilN(\nabla_V \calS_0 f) \right)^{\frac{n}{n+1}} d\xi \right)^{\frac{n+1}{n}},
    \end{align*}

    For the term $I_3$, similar to (42) on \cite[pp.37]{XTangSchrodinger} we have 
    \begin{align*}
        |I_3|\le & \frac{C}{t^n}\left( \int_{Q_t(x,0)} V^qd\xi d\tau\right)^{\frac{1}{2q}}\left( \int_{Q_{t}(x,0)}\left(V^\frac{1}{2}\mathcal{L}^{-1}\DIV (A-A_0)\nabla\calS _0 f\right)  ^{\frac{2q}{2q-1}}d\xi d\tau\right)^{1-\frac{1}{2q}} \\
        \le &  C\left( \fint_{Q_{ct}(x)}\left( \tilN\left(V^\frac{1}{2}\mathcal{L}^{-1}\DIV (A-A_0)\nabla\calS _0 f\right) \right) ^{\frac{2q}{2q-1}\frac{n}{n+1}}d\xi\right)^{\left( 1-\frac{1}{2q} \right)\frac{n+1}{n}}
    \end{align*}
for $0<t<\rho(x)$. Then we can conclude that 
\begin{align*}
    \int_{\rn}\sup_{0<t<\rho(x)}\left| \varphi_t\ast \partial_\nu (\calS-\calS_0)f \right|^p dx\le C\epsilon_0\|\nabla_V \calS_0 f\|_{\tilde{T}_\infty^p}^p\le C\|f\|_{H^p_\mathcal{L}}^p.
\end{align*} 
\end{proof}

\begin{theorem}There exists a $0<\delta<1$ and ${\varepsilon}>0$ such that $1<p\le 2+\varepsilon$ and $0\le \beta<\delta$ we have
    \begin{align}
        \int_{\rn}\left(\int_{|y-x|<\gamma t}|t\nabla_V \calS \DIV_V F|^2\frac{dydt}{t^{n+1}}\right)^{\frac{p^\prime}{2}}dx\le& C\|F\|_{p^\prime}^{p^\prime},\label{square Lp}\\
        \sup_{Q}\frac{1}{|Q|^{1+\frac{2\beta}{n}}}\int_{T_Q}|t\nabla_V \calS \DIV F|^2\frac{dxdt}{t}\le& C\|F\|_{\Lambda^\beta}^2,\label{square S Lambda beta}\\
        \sup_{Q}\frac{1}{|Q|^{1+\frac{2\beta}{n}}}\int_{T_Q}|t\nabla_V \calS  f|^2\frac{dxdt}{t}\le& C\|f\|_{\frac{n}{1-\beta}}^2,\label{square S n n-beta}\\
        \sup_{Q}\frac{1}{|Q|^{1+\frac{2\beta}{n}}}\int_{T_Q}|t\nabla_V \mathcal{D} f|^2\frac{dxdt}{t}\le& C\|f\|_{\Lambda^\beta_\mathcal{L}}^2.\label{square D Lambda beta}
    \end{align}
\end{theorem}
\begin{proof}
    We argue as in Corollary \ref{square function carleson t independent} by duality, then by Theorem \ref{nabla L -1 div tent space t dependent} we reach the desired result.
\end{proof}

\begin{theorem}There exists a $0<\delta<1$ and ${\varepsilon}>0$ such that $1<p\le 2+\varepsilon$ and $0\le \beta<\delta$ we have
    \begin{align*}
        \lnorm\calN ( \mathcal{D} f)\rnorm_{p^\prime}\le & C\|f\|_{p^\prime},\\
        \lnorm  \mathcal{D} f\rnorm_{\Lambda^\beta_\mathcal{L}(\rnp_+)}\le & C\|f\|_{\Lambda^\beta_\mathcal{L}},\\
        \sup_{t>0}\lnorm  \mathcal{D} f(\cdot,t)\rnorm_{\Lambda^\beta_\mathcal{L}(\rnp_+)}\le & C\|f\|_{\Lambda^\beta_\mathcal{L}}.
    \end{align*}
\end{theorem}
\begin{proof} 
    By the equivalence of norms $\left\|\tilN(\mathcal{D}f)\right\|_{p^\prime}$ and $\|\calN(\mathcal{D}f)\|_{p^\prime}$ it suffices for us to consider $\|\mathcal{D}f\|_{\tilde{T}^{p^\prime}_\infty}$.
    \begin{align*}
        \|\mathcal{D}f\|_{\tilde{T}_{\infty}^{p^\prime}}=&\sup_{\|G\|_{\tilde{T}_1^{p}}\le 1}\left| \int_{\rn} f(x) \partial_{\nu^\ast} {\mathcal{L}^\ast}^{-1} \left( \frac{G}{t} \right)(x,0) dx \right|\\
        \le& \sup_{\|G\|_{\tilde{T}_1^{p}}\le 1} \left\|\nabla _V {\mathcal{L}^{\ast} }^{-1}\frac{G}{t}\right\|_{\tilde{T}_\infty^{p}}\|f\|_{p^\prime}\\
        \le & C\|f\|_{p^\prime}.
    \end{align*}

    Considering $\|\mathcal{D}f\|_{\Lambda^\beta _\mathcal{L}(\rnp_+)}$, we set a cube $Q_r =Q_r(x_0,t_0)\cap \rnp_+$. 
    
    If $r\ge t_0$, by a variant of Poincar\'e inequality proved in \cite{NewPoincareInequality}, for any domain $D$ there exists a constant $c_D$ such that the inequality
    \begin{align*}
        \fint_{D}|u-c_D|^2 dX\le \fint_D \dist(X,\partial D )^2|\nabla u|^2 dX
    \end{align*}
    then recalling \rref{square D Lambda beta} we have
    \begin{align*}
        \frac{1}{r^{2\beta}}\fint_{Q_r}|\mathcal{D}f-c_Q|^2 dxdt\le& \frac{C}{r^{2\beta}}\fint_{Q_r} t^2|\nabla \mathcal{D}f|^2 dxdt\\
        \le &\frac{C}{r^{2\beta}}\int_0^{t_0+r}\fint_{Q_r(x_0)} t|\nabla \mathcal{D}f|^2 dxdt\le C\|f\|_{\Lambda^\beta_\mathcal{L}}.
    \end{align*}

    If $\frac{t_0}{4}\le r< t_0$, it is easy to check $$\frac{1}{r^{2\beta}}\fint_{Q_{r}}|\mathcal{D}f-c_Q|^2dxdt\le \frac{C}{t_0^{2\beta}}\int_{t_0-r}^{t_0+r}\fint_{Q_{r}(x_0)}t|\nabla\mathcal{D}f|^2 dxdt\le C\|f\|_{\Lambda^\beta_\mathcal{L}}.$$
    
    If $r<\frac{t_0}{4}$, choosing $c_Q=\Avg{Q_{2r}(x_0,t_0)}\mathcal{D}f$ we have
    \begin{align*}
        \frac{1}{r^{2\beta}}\fint_{Q_r}|\mathcal{D}f-c_Q|^2 dxdt\le&\frac{C}{r^{2\beta}}\fint_{Q_{2r}}|\mathcal{D}f-c_Q|^2 dxdt + Cr^{2-2\beta}\mathfrak{m}\left(Q_{2r}\right)|c_Q|\\
        \le & C r^{2-2\beta} \fint_{Q_{2r}}|\nabla_V \mathcal{D}f|^2 dxdt \\
        \le & C {t_0}^{2-2\beta} \fint_{Q_{\frac{t_0}{2}}}|\nabla_V \mathcal{D}f|^2 dxdt \\
        \le & \frac{C}{t_0^{2\beta}}\int_{\frac{t_0}{2}}^{\frac{3t_0}{2}}\fint_{Q_{\frac{t_0}{2}}(x_0)}t|\nabla_V \mathcal{D}f|^2 dxdt\\
        \le &C\|f\|_{\Lambda^\beta_\mathcal{L}}.
    \end{align*}

    Moreover, if $r>\rho(x_0)$, letting $f=f\chi_{Q_{16r}}+\sum_{k=5}^\infty f\chi_{\Theta_{2^k r}}\defeq f_4+\sum_{k=5}^\infty f_k$ we have
    \begin{align*}
        &\frac{1}{r^{2\beta}}\fint_{Q_{r}}|\mathcal{D}f_4|^2dxdt+\frac{1}{r^{2\beta}}\fint_{Q_{r}}|\mathcal{D}f_4(x,t_0)|^2dx\\\le& \frac{C}{r^{2\beta}}\fint_{Q_r}|f_4|^2 dx\le C\|f\|^2_{\Lambda^\beta_\mathcal{L}}. 
    \end{align*}
    For $k\ge 5$, noticing that $\mathcal{D}f_k$ is a solution in $\rnp\setminus \left( \Theta _{2^k r}(x_0)\times\{0\} \right)$ we have
    \begin{align*}
        &\frac{1}{r^{2\beta}}\fint_{Q_{r}}|\mathcal{D}f_k|^2dxdt+\frac{1}{r^{2\beta}}\fint_{Q_{r}}|\mathcal{D}f_k(x,t_0)|^2dx\\
        \le & \frac{C}{r^{2\beta}(1+2^k rm_V(x_0))^N}\fint_{Q_{2^{k-2}r}}|\mathcal{D}f_k|^2dxdt\\
        \le& \frac{C}{2^{2k\beta+\delta}r^{2\beta}}\fint_{Q_{2^{k-2}r}}|\mathcal{D}f_k|^2dxdt\\
        \le& \frac{C}{2^{2k\beta+\delta}r^{2\beta}}\fint_{(\Theta_{2^k r})}|f_k|^2 dx \le C2^{-k\delta}\|f\|^2_{\Lambda^\beta_\mathcal{L}},
    \end{align*}
    thus we get 
    \begin{align*}
        \frac{1}{r^{2\beta}}\fint_{Q_{r}}|\mathcal{D}f|^2dxdt+\frac{1}{r^{2\beta}}\fint_{Q_{r}}|\mathcal{D}f(x,t_0)|^2dx\le C\|f\|^2_{\Lambda^\beta_\mathcal{L}}.
    \end{align*}

    Finally we consider $\|\mathcal{D}f(\cdot,t)\|_{\Lambda^\beta_\mathcal{L}} $. We pair $\mathcal{D}f(x,t)$ with an atom $a(x)$ in $H^p_\mathcal{L}$, supported in $Q_r(x_0)$. If $r>\rho(x_0)\defeq \rho_0$, similar as above we have
    \begin{align*}
        \left| \int_{Q_{r}}\mathcal{D}f(x,t)a(x)dx \right|
        \le C\|f\|_{\Lambda^\beta_\mathcal{L}}.
    \end{align*}

    If $r\le \rho_0$, letting $f=f_{4Q}+(f-f_{4Q})\chi_{Q_{4r}}+\sum_{k=3}^\infty{(f-f_{4Q})\chi_{\Theta_{2^k r}}}\defeq f_{4Q}+\tilde{f}_2+\sum_{k=3}^\infty \tilde{f}_k$, where $f_{4Q}=\Avg{Q_{4r}}f$ being a constant, we have
    \begin{align*}
        \left| \int_{Q_{r}}\mathcal{D}\tilde{f}_2(x,t)a(x)dx \right|\le& C r^{n-\frac{n}{p}}\left( \fint_{Q_{4r}}|f-f_{4Q}|^2 dx \right)^\frac{1}{2}\\\le& Cr^{n-\frac{n}{p}+\beta}\|f\|_{\Lambda^\beta_\mathcal{L}}\le C\|f\|_{\Lambda^\beta_\mathcal{L}},
    \end{align*}
    and
    \begin{align*}
         \left| \int_{Q_{r}}\mathcal{D}\tilde{f}_k(x,t)a(x)dx \right|
         =&\left| \int_{Q_{r}}\left( \mathcal{D}\tilde{f}_2(x,t) -\mathcal{D}\tilde{f}_k(x_0,t)\right)a(x)dx \right|
         \\\le & C r^{n-\frac{n}{p}} r^\alpha(2^{k}r)^{-\alpha}\left( \fint_{Q_{2^{k-1}r}} |\mathcal{D}\tilde{f}_k|^2 d\xi d\tau\right)\\
         \le & Cr^{n-\frac{n}{p}}2^{-k\alpha} \left( \fint_{Q_{2^{k-1}r}} |f-\Avg{Q_{2^{k-1}r}}f|^2 d\xi d\tau\right)\\
         \le & C r^{n-\frac{n}{p}+\beta}2^{k(\beta-\alpha)}\|f\|_{\Lambda^\beta_\mathcal{L}},
    \end{align*}
    thus
    \begin{align*}
        \left| \int_{Q_{r}}\mathcal{D}\left( \sum_{k=3}^\infty\tilde{f}_k \right)(x,t)a(x)dx \right|\le C\|f\|_{\Lambda^\beta_\mathcal{L}}.
    \end{align*}

    For the term involving the constant $f_{4Q}$, by duality and divergence theorem we have
    \begin{align*}
        \int_{Q_{r}}\mathcal{D}f_{4Q}(x,t)a(x)dx =&f_{4Q} \int_{\rn} \partial_\nu \calS a(x,t)dx \\=&f_{4Q}\int_t^\infty \int_{\rn}V(\xi)\calS a(\xi,\tau) d\xi d\tau\\
        = & \int_t^\infty \int_{\rn}\int_{\rn}V(\xi)\Gamma(\xi,\tau|x,0)a(x)dx d\xi d\tau.
    \end{align*}

    Since the fundamental solution $\Gamma$ for the perturbed operator $A(x,t)$ shares the same pointwise estimate as the one for $A_0$, we can derive via similar methods in the proof of \cite[Theorem 3.3]{XTangSchrodinger} that
    \begin{align*}
        \left| \int_{Q_{r}}\mathcal{D}f_{4Q}(x,t)a(x)dx \right|=&|f_{4Q}|\left| \int_{\rn} \partial_\nu \calS a(x,t)dx \right|\\
        \le & C\left( \frac{r}{\rho(x_0)} \right)^\alpha r^{n-\frac{n}{p}}|f_{4Q}|\\
        \le & C\left( \frac{r}{\rho_0} \right)^{\alpha-\beta}r^{n-\frac{n}{p}+\beta}\|f\|_{\Lambda^\beta _\mathcal{L}}\\
        \le & C\|f\|_{\Lambda^\beta _\mathcal{L}}.
    \end{align*}
The second-to-last step is supported by $|f_{4Q}|\le Cr^\beta\|f\|_{\Lambda^\beta _\mathcal{L}}\left( \frac{\rho_0}{r} \right)^\beta$ when $\beta>0$ and $r<\rho_0$. If $\beta=0$ we have $|f_{4Q}|\le Cr^\beta\|f\|_{\Lambda^\beta _\mathcal{L}}\ln\left( 1+\frac{\rho_0}{r} \right)$, whose logarithmic term can be absorbed by $\left( \frac{r}{\rho_0} \right)^\alpha$ for $r<\rho_0$, hence the conclusion also holds.
\end{proof}


Finally we prove the finiteness of $\left\|\nabla_V \mathcal{L}^{-1}\left( f_1+V^{\frac{1}{2}}f_2 \right)\right\| _{\tilde{T}_\infty^p}$ to ensure the small $\epsilon$ argument can work.
\begin{lemma}\label{finiteness 1}
    Given $\frac{n}{n+\delta}<p<2+\varepsilon$, for every $f_1,f_2\in C_c^\infty(\rnp_+)$, let $f=f_1+\DIV_V f_2$ and $u=\mathcal{L}^{-1}f,\,u_0=\mathcal{L}_0^{-1}f$, we have $\left\|\nabla_V u\right\| _{\tilde{T}_\infty^p}<\infty$ once if $\left\|\nabla_V u_0\right\| _{\tilde{T}_\infty^p}<\infty$ is given.
\end{lemma}

\begin{proof}
    For fixed $\epsilon>0$ write $E=\frac{1}{\epsilon}$, and define the union of two rectangular region $\square_{\epsilon}=Q_{E}(0)\times\left((-E,-\epsilon)\cup(\epsilon,E)\right)$, and divide its complement $\square_{\epsilon}^\complement$ into the ``interior'' part $I_\epsilon=Q_E(0)\times (-\epsilon,\epsilon)$ and the ``exterior'' part $S_\epsilon=\left( Q_{E}(0)\times (-E,E) \right)^\complement$.

    Let be the operator with locally modified coefficients, namely $\mathcal{L}_\epsilon=-\DIV({A}_\epsilon \nabla)+V$, where $A_\epsilon=A$ on $\square_\epsilon$ and $A_0$ on $\square_\epsilon^\complement$. Writing $u_\epsilon=\mathcal{L}_\epsilon^{-1}f$, then by the property of Carleson measure we have
    \begin{align*}
        \left\| \nabla_V u_\epsilon\right\|_{\tilde{T}^p_\infty}\le C\left\|\nabla_V u_0\right\|_{\tilde{T}_\infty^p}
    \end{align*}
    where $C$ independent of $\epsilon$. As $\left\|\nabla_V u_0\right\|_{\tilde{T}_\infty^p}$ is finite, we only need to prove 
    \begin{align}\label{truncated maximal function finiteness to be proved}
        \int_{Q_\frac{M}{2}(0)}\tilN_{m,M}\left(\nabla_V (u-u_\epsilon)\right)^p(x) dx\le C_{\epsilon,m,M}
    \end{align}
    where the truncated maximal function 
    \begin{align*}
        \tilN_{m,M}(v)(x)=\sup_{\underset{m<t^\prime<M}{|x^\prime-x|<\gamma t^\prime}}\left( \fint_{Q_{\theta t^\prime}(x^\prime,t^\prime)}|v|^2 d\xi d\tau \right)^\frac{1}{2}
    \end{align*} 
    and the constant $C_{\epsilon,m,M}\rightarrow 0$ as $\epsilon\rightarrow 0$ for every fixed $0<m<M$.

    First we consider $2\le p< 2+\varepsilon$. Pick a point $Y_0=(y_0,s_0)\in Q_{M}(0)\times (m,M)$ and a cube $Q_r =Q_r(Y_0)$ where $r=\theta s$. For $(y,s)\in Q_r(Y_0)$ we have

    \begin{align*}
        & u(y,s)-u_\epsilon(y,s)
        \\=&\mathcal{L}^{-1}\DIV \chi_{\square_\epsilon^\complement}(A-A_0) \nabla \mathcal{L}_\epsilon^{-1} f
        \\=& \int_{\rnp_+}\nabla_{(\xi,\tau)}\Gamma(y,s|\xi,\tau)\left( \chi_{I_\epsilon}(\xi,\tau)(A(\xi,\tau)-A_0(\xi)) \nabla u_\epsilon(\xi,\tau)+ \chi_{S_\epsilon}(A-A_0) \nabla u_\epsilon \right)d\xi d\tau\\
        \defeq& U_I+U_S.
    \end{align*}

    The term $U_I$ has an upper bound given by
    \begin{align*}
        |U_I(y,s)|\le C\left\|\chi_{I_\epsilon}\tau \nabla_{V,(\xi,\tau)}(y,s|\xi,\tau)\right\|_{T_2^{p^\prime}}\le C\epsilon^{\frac{n+1}{2}-\frac{n}{p^\prime}}m^{\frac{1-n}{2}}.
    \end{align*}

    For $U_S$ we have
    \begin{align*}
        \fint_{Q_{r}(Y_0)}|\nabla U_S(y,s)|^2 dyds\le & \frac{C}{m^2}\fint_{Q_{2r}}|U_S(y,s)-U_S(Y_0)|^2 dyds +C\mathfrak{m}(Q_{2r})^2|U_S(Y_0)|^2\\
        \le & \frac{C}{m^2}\sup_{(y,s)\in Q_{2r}}|U_S(y,s)-U_S(Y_0)|^2 +C\mathfrak{m}(Q_{2r})^2|U_S(Y_0)|^2\\
        \defeq & \sup_{(y,s)\in Q_{2r}}U_{S1}(y,s)^2+U_{S2}^2.
    \end{align*}

    The term $U_{S1}$ is bounded by
    \begin{align*}
        U_{S1}(y,s)\le& \frac{C}{m}\sum_{k=1}^\infty \left\|\mathcal{A}_2\left( \chi_{\Theta_{2^k E}(0,0)}\tau\nabla_{\xi,\tau} \left( \Gamma(y,s|\xi,\tau)-\Gamma(Y_0|\xi,\tau) \right) \right)\right\|_{L^{p^\prime}\left(Q_{C2^k E}(0)\right)}\\
        \le &\frac{C}{m}\sum_{k=1}^\infty \left( \frac{2^k}{\epsilon} \right)^{\frac{n}{p^\prime}-\frac{n}{2}-\frac{1}{2}}\left( \int_{\tilde{\Theta}_{2^k E}(0,0)} |\Gamma(y,s|\xi,\tau)-\Gamma(Y_0|\xi,\tau)|^2d\xi d\tau\right)^\frac{1}{2}\\
        \le & \frac{C}{m}\sum_{k=1}^\infty \left( \frac{\epsilon M}{2^k} \right)^\alpha \left( \frac{2^k}{\epsilon} \right)^{\frac{n}{p^\prime}-\frac{n}{2}+\frac{1}{2}-n+\frac{n+1}{2}}\\
        \le &\frac{C M^{\alpha}}{m}\epsilon^{n-\frac{n}{p^\prime}+\alpha-1},
    \end{align*}
    and the term $U_{S2}$ can be estimated as
    \begin{align*}
        U_{S2}=&\frac{C}{m}\min\left\{ \left( \frac{r}{\rho(y_0)} \right)^{\delta_0} ,1\right\}\left| \int_{\rnp_+}\nabla_{(\xi,\tau)}\Gamma(Y_0|\xi,\tau)\chi_{S_\epsilon}(\xi,\tau)(A-A_0) \nabla u_\epsilon d\xi d\tau \right|\\
        \le&\frac{C}{m}\min\left\{ \left( \frac{r}{\rho(y_0)} \right)^{\delta_0} ,1\right\}\left\| \chi_{S_\epsilon}\cdot\tau \nabla_{(\xi,\tau)}\Gamma(Y_0|\xi,\tau) \right\|_{T^{p^\prime}_2}\\
        \le &\frac{C}{m}\min\left\{ \left( \frac{r}{\rho(y_0)} \right)^{\delta_0} ,1\right\}\sum_{k=1}^\infty \left( \frac{2^k}{\epsilon} \right)^{\frac{n}{p^\prime}-\frac{n}{2}-\frac{1}{2}}\left( \int_{\tilde{\Theta}_{2^k E}(0,0)} |\Gamma(Y_0|\xi,\tau)|^2d\xi d\tau\right)^\frac{1}{2}\\
        \le &\frac{C}{m}\min\left\{ \left( \frac{r}{\rho(y_0)} \right)^{\delta_0} ,1\right\}\sum_{k=1}^\infty \left( \frac{2^k}{\epsilon} \right)^{\frac{n}{p^\prime}-\frac{n}{2}+\frac{1}{2}-n+\frac{n+1}{2}}\left(  1+\frac{2^k E}{\rho(y_0)}\right)^{-N}\\
        \le &\frac{C M^{\delta_0}}{m}\epsilon^{n-\frac{n}{p^\prime}+\delta_0-1}
    \end{align*}

    To proceed the proof, we discuss the endpoint case when $1-\varepsilon ^\prime <p\le 1$. It suffices to prove 
    \begin{align*}
        \left\|\chi_{\square_\epsilon^\complement} (\xi,\tau)\cdot\tau\nabla _V\Gamma(y,s|\xi,\tau)\right\|_{T_{2,\beta}^\infty}\le C_{\epsilon,m,M}
    \end{align*}
    for $(y,s)\in Q_{M}(0)\times\left(\frac{m}{2},2M\right)$, and the function $C_{\epsilon,m,M}\rightarrow 0$ as $\epsilon\rightarrow 0$ for fixed $0<m<M$. 

    First we consider the part supported in $S_\epsilon$. Pick a cube $Q_r=Q_r(x_0)$, if $r<\sigma E$ we have
    \begin{align*}
        &\frac{1}{r^{n+2\beta}}\int_{T_Q}\chi _{S_\epsilon}\cdot\tau|\nabla _V\Gamma(y,s|\xi,\tau)|^2 d\xi d\tau\\
        \le &\frac{1}{r^{n-1+2\beta}}\int_{T_Q\cap S_\epsilon}|\nabla _V\Gamma(y,s|\xi,\tau)|^2 d\xi d\tau
        \\\le & \frac{C\chi_{|x_0|>(1-3\sigma)E}}{r^{2\beta}}\left( \fint_{-r}^{2r}\fint_{Q_{2r}}\left| \Gamma(y,s|\xi,\tau)-\Gamma(y,s|x_0,0) \right|^2 d\xi d\tau +r^2\mathfrak{m}(Q_{2r})^2|\Gamma(y,s|x_0,0)|^2\right) \\
        \defeq & S_{(1)} +S_{(2)}.
    \end{align*}

    For $S_{(1)}$ we have
    \begin{align*}
        S_{(1)}\le \frac{C}{r^{2\beta}}\left( \frac{r}{E} \right)^{2\alpha}E^{-2n+2}\le C\epsilon^{2\beta+2n-2},
    \end{align*}
    and for $S_{(2)}$ we have
    \begin{align*}
        S_{(2)}\le& \frac{C}{r^{2\beta}}\frac{\min\left\{ \left( \frac{r}{\rho(x_0)},1 \right)^{\delta_0} \right\}}{\left(1+\frac{E}{\rho(x_0)}\right)^N E^{2n-2}}
        \\\le & Cr^{\delta_0-2\beta} \epsilon^{2n-2+\delta_0}\le C \epsilon^{2n-2+2\beta}.
    \end{align*}

    If otherwise $r\ge \sigma E$, we have 
    \begin{align*}
        \frac{1}{r^{n+2\beta}}\int_{T_Q}\chi _{S_\epsilon}\cdot\tau|\nabla _V\Gamma(y,s|\xi,\tau)|^2 d\xi d\tau
        \le C\epsilon^{2n-2+2\beta}.
    \end{align*}

    Finally we consider the  part in $I_\epsilon$. If $r<\sigma m$ we have
    \begin{align*}
        &\frac{1}{r^{n+2\beta}}\int_{T_Q}\chi _{I_\epsilon}\cdot\tau|\nabla _V\Gamma(y,s|\xi,\tau)|^2 d\xi d\tau\\
        \le &\frac{C\min\left\{ r,\epsilon \right\}}{r^{n+1+2\beta}}\int_{T_Q\cap I_\epsilon}|\nabla _V\Gamma(y,s|\xi,\tau)|^2 d\xi d\tau
        \\\le & \frac{C\min\left\{ r,\epsilon \right\}}{r^{1+2\beta}}\left( \fint_{-r}^{2r}\fint_{Q_{2r}}\left| \Gamma(y,s|\xi,\tau)-\Gamma(y,s|x_0,0) \right|^2 d\xi d\tau +r^2\mathfrak{m}(Q_{2r})^2|\Gamma(y,s|x_0,0)|^2\right) \\
        \defeq & I_{(1)} +I_{(2)}.
    \end{align*}

    For $I_{(1)}$ we have
    \begin{align*}
        I_{(1)}\le \frac{C\min\left\{ r,\epsilon \right\}}{r^{1+2\beta}}\left( \frac{r}{m} \right)^{2\alpha}m^{-2n+2}\le C \epsilon^{2(\alpha-\beta)}m^{-2n-2-2\alpha},
    \end{align*}
    and for $I_{(2)}$ we have
    \begin{align*}
        I_{(2)}\le & \frac{C\min\left\{ r,\epsilon \right\}}{r^{1+2\beta}}\frac{\min\left\{ \left( \frac{r}{\rho(x_0)},1 \right)^{\delta_0} \right\}}{\left(1+\frac{m}{\rho(x_0)}\right)^N m^{2n-2}}\\
        \le&  C\epsilon^{\delta_0-2\beta}m^{-2n-2-\delta_0}.
    \end{align*}

    Moreover if $r\ge \sigma m$, we have
    \begin{align*}
        \frac{1}{r^{n+2\beta}}\int_{T_Q}\chi _{I_\epsilon}\cdot\tau|\nabla _V\Gamma(y,s|\xi,\tau)|^2 d\xi d\tau
        \le C \epsilon m^{-2\beta-2n+1}.
    \end{align*}

    Then \rref{truncated maximal function finiteness to be proved} is proved and the conclusion can be deduced by interpolation.
\end{proof}

\section{Solvability and Uniqueness}\label{solvabilityanduniqueness4}

\begin{theorem}
    There exists an $\epsilon_0>0 $ and $\varepsilon>0$,$0<\delta<1$, such that for $A=A_0+\epsilon_0\tilde{A}$ or $\|\tilde{A}\|_C\le 1$ and $\frac{n}{n+\delta}<p<2+\varepsilon$, the operators $\frac{I}{2}+\tilde{\mathcal{K}}:H^p_\mathcal{L}\rightarrow H^p_\mathcal{L}$ or the operator $\calS: H^p_\mathcal{L}\rightarrow H^{1,p}_V$ are invertible, given the invertibility of $\frac{I}{2}+\tilde{\mathcal{K}}_0$ and $\calS_0$ respectively. The operator $\frac{I}{2}-\mathcal{K}:L^{p^\prime}\rightarrow L^{p^\prime}$ or $\Lambda_\mathcal{L}^\beta\rightarrow \Lambda^\beta_\mathcal{L}$ is invertible given the invertibility of $\frac{I}{2}-\mathcal{K}$ for $0\le \beta<\delta$.
\end{theorem}
\begin{proof}
    From the proof of Theorem \ref{perturbed single layer potential} we get the perturbation estimate
    \begin{align*}
        &\|\nabla_{x} (\calS-\calS_0) f(\cdot,0)\|_{H^p} +\left\|V^{\frac{1}{2}} (\calS-\calS_0) f(\cdot,0)\right\|_{p}+\|\partial_\nu (\calS-\calS_0) f(\cdot,0)\|_{H^p_\mathcal{L}} \\
        \le&\|\nabla_V (\calS-\calS_0) f\|_{\tilde{T}_\infty^p}\\\le& \epsilon_0\|\nabla_V \calS_0 f\|_{\tilde{T}_\infty^p}\le \epsilon_0 \|f\|_{H^p_\mathcal{L}}.
    \end{align*}

    By the property of invertible operators we know that $\mathcal{S}:H^p_\mathcal{L}\rightarrow H^{1,p}_V$ or $\frac{I}{2}+\tilde{\mathcal{K}}:H^p_\mathcal{L}\rightarrow H^p_\mathcal{L}$ is invertible provided that $\mathcal{S}_0:H^p_\mathcal{L}\rightarrow H^{1,p}_V$ or $\frac{I}{2}+\tilde{\mathcal{K}}_0:H^p_\mathcal{L}\rightarrow H^p_\mathcal{L}$ is respectly invertible. 

    Taking the dual argument we see that 
    \begin{align*}
        \|(\mathcal{D}-\mathcal{D}_0)f(\cdot,0)\|_{p^\prime}\le \epsilon_0\|f\|_{{p^\prime}},\\
        \|(\mathcal{D}-\mathcal{D}_0)f(\cdot,0)\|_{\Lambda_\mathcal{L}^\beta}\le \epsilon_0\|f\|_{\Lambda_\mathcal{L}^\beta},
    \end{align*}
    thus the theorem is proved.
\end{proof}

Next we go on to prove the uniqueness of solution. Note that the boundary regularity condition is not always true in our situation, therefore the pointwise estimate of $L^2$-Green function may not behave well at the boundary. Therefore we should prove uniqueness assuming the solvability of certain relevant boundary value problem.
\begin{theorem}There exist $\varepsilon>0,\, 0<\varepsilon^\prime<1$ such that the following uniqueness statements hold:
    \begin{enumerate}[label=(\roman*)]
        \item Let $u$ satisfies $\mathcal{L}u=0$ and $\left\|\tilN(\nabla_V u)\right\|_p<\infty$ for some $1<p<2+\varepsilon$, with boundary data $ \nabla_{x,V} u=0$. Assuming $(D)_{p^\prime}$ is solvable, then $u=0$.
        
        \item Let $u$ satisfies $\mathcal{L}u=0$ and $\left\|\calN(u)\right\|_{p^\prime}<\infty$ for some $1<p<2+\varepsilon$, with boundary data $  u=0$. Assuming $(R)_{p}$ is solvable, then $u=0$.
        
        \item  Let $u$ satisfies $\mathcal{L}u=0$ and $\left\|\tilN(\nabla_V u)\right\|_p<\infty$ for some $1-\varepsilon^\prime<p<2+\varepsilon$, with boundary data $ \partial_\nu u=0$. Assuming the boundary layer potential $\frac{I}{2}+\tilde{\mathcal{K}}$ are invertible and $(R)_p$ is uniquely solvable, then $u=0$.

    \end{enumerate}
\end{theorem}
\begin{proof}
    We need to give a pointwise estimate of the Green function $G(x,t|\xi,\tau)$. Fot this we must prove the following lemmas regarding the $L^p$ norm on slices and tent space estimate of the fundamental $\Gamma(x,t|\xi,\tau)$.

    \begin{lemma}\label{lemma for uniqueness 1}For $1<p<2+\varepsilon$ we have
        \begin{align*}
            \left\|\nabla_V\Gamma (x,t|\cdot,0)\right\|_p\le {C}{t^{\frac{n(1-p)}{p}}}.
        \end{align*}
    \end{lemma}

    \begin{proof}[Proof of Lemma \ref{lemma for uniqueness 1}]
        Fix a point $X=(x,t)$, and let $K_{X}$ be the cone with vertex $\left(x,\frac{t}{2}\right)$ and aperture $1$. Modify the coefficient to $\tilde{A}(\xi,\tau)$ which equals $A_0(\xi)$ on $K_{X}^\complement$ and $A(\xi,\tau)$ on $K_{X}$. Let $\tilde{\mathcal{L}}$ and $\tilde{\Gamma}$ be the corresponding operator and fundamental solution.  Then we have 
        \begin{align*}
            \left\|\nabla\tilde{\Gamma}(x,t|\cdot,0)\right\|_p\le Ct^\frac{n(1-p)}{p},
        \end{align*}
        hence all we need is to prove
        \begin{align*}
            \left\|\chi_{K_{X}^\complement}\nabla_V \tilde{\Gamma}(x,t|\cdot,\cdot)\right\|_{\tilde{T}^p_\infty}\le C t^\frac{n(1-p)}{p}.
        \end{align*}
        For $(y,s)$ given, let the cube $Q_{r}=Q_r(y,s)$ with $r=\theta s$, $0<\theta<1$ chosen small enough such that $(x,t)\notin Q_{2r}(y,s)$ for every $(y,s)\in K_X^\complement$.
        The only difference from \cite[Lemma 8.1]{SmallCarleson} is that 
        \begin{align*}
            &\left( \fint_{Q_{r}}|\nabla_V \tilde{\Gamma }(x,t|\xi,\tau)|^2d\xi d\tau \right)^\frac{1}{2}\\
            \le & \frac{C}{s}\fint_{Q_{2r}}|\Gamma(x,t|\xi,\tau)-\Gamma(x,t|\xi,0)|d\xi d\tau+\fint_{Q_{2r}}|\Gamma(x,t|\xi,0)-c_Q|d\xi +C\mathfrak{m}(Q_{2r})|c_Q|\\
            \le & C\sup_{(\xi,\tau)\in T_{Q_{cr}}} |\partial_t \Gamma(x,t|\xi,\tau)|+C\fint_{Q_{2r}}|\nabla_V \Gamma(x,t|\xi,0)|d\xi\\
            \le & C(|x-y|+t)^{-n}+C\mathcal{M}(\Gamma(x,t|\cdot,0))(y),
        \end{align*}
        where $c_Q=\Avg{Q_{2r}}\Gamma(x,t|\cdot,0)$, thus the conclusion follows.
    \end{proof}

    \begin{lemma}\label{lemma for uniqueness 2}For $1<p<2+\varepsilon$ we have
        \begin{align*}
            \left\|\chi_{K_{X}^\complement}\nabla_V \Gamma(x,t|\cdot,\cdot)\right\|_{\tilde{T}^p_\infty}\le C t^\frac{n(1-p)}{p}.
        \end{align*}
    \end{lemma}

    The proof is almost the same as in \cite[Lemma 8.8]{SmallCarleson} and we omit the details. Given Lemma \ref{lemma for uniqueness 1} and \ref{lemma for uniqueness 2} above, we can use them to get pointwise estimate for $G$ in the domain $\tilde{K}_{X}^\complement$ given the solvability of $(R)_p$, that is
    \begin{align*}
        |G(x,t|y,s)|\le |G(x,t|y,0)|+s\tilN \left(\chi_{K_{X}^\complement}\nabla _V \Gamma(x,t|\cdot,\cdot)\right)(y)+s\tilN \left( \nabla_V v^{X} \right)(y),
    \end{align*}
    where $v^X(y,s)$ is the solution of $(R)_p$ with boundary data $g(y)=\Gamma(x,t|y,0)$.
    Thus by the solvability of $(R)_p$ we have
    \begin{align*}
        \left\|G(x,t|\cdot,s)\chi_{|\cdot-x|\ge 2s-\frac{t}{2}}\right\|\le Cst^{-\frac{n}{p^\prime}}.
    \end{align*}

    If $(D)_p$ is given, we only need to check $\left\|G(x,t|\cdot,s)\right\|_{L^q(Q_R(x))}\rightarrow 0$ as $s\rightarrow 0$ and $$\left\|G(x,t|\cdot,\cdot)\right\|_{L^q(Q_
    R(x)\times (R,2R))}\rightarrow 0$$ as $R\rightarrow \infty$, which are relatively easy to verify. Then the uniqueness is proved exactly in the same way of \cite[Prop. 8.19]{SmallCarleson}.
\end{proof}
Regarding uniqueness when $\frac{n}{n+1}<p\le 1$, we require the operator $\mathcal{L}_0$ and $\mathcal{L}_0^\ast$ to satisfy local boundedness and H\"older continuity near the boundary, such that the pointwise estimate for Green function is valid.  For $\Lambda^\beta_\mathcal{L}$ boundary value problems, demonstrating their uniqueness demands more delicate estimates for layer potentials on more complicated function spaces, which we are not able to obtain up to now.

At the end of this paper we investigate boundary value of solutions. About solutions with finite maximal function norm of total gradient $\nabla_V u$, discussions are adequate in \cite[Theorem 5.3]{XTangSchrodinger}.
However it is difficult to obtain a well-defined boundary value for weak solutions with finite square function estimate, non-tangential maximal function of $u$ or Carleson estimate of $t\nabla_V u$ if the coefficient is not nice enough. We only consider cases where solutions can be represented by the double layer potential, that is $u=\mathcal{D}f$ for some $f$ in certain spaces.
\begin{theorem}
    Suppose $u$ is given by $u=\mathcal{D}f$, then there exist $\varepsilon>0,\,0<\delta<1$ such that the following holds.
       
    \begin{enumerate}[label=(\roman*)]
        \item If $f\in C_c^\infty(\rn)$, then 
        \begin{align*}
            u(\cdot,t)\rightarrow u(\cdot,0)(t \rightarrow 0)
        \end{align*}
        in the sense of tempered distributions.
        \item If $f\in L^{p^\prime}$ for $1<p<2+\varepsilon$, then there exists a $g\in L^{p^\prime}$ such that
        \begin{align*}
            u(\cdot ,t)\overset{W}{\rightarrow} g(t\rightarrow 0)
        \end{align*}
        in the sense of weak convergence, and $L^p$ convergence on compact subsets.
        \item  If $f\in \Lambda^\beta _\mathcal{L}$ for $0\le \beta <\delta$, then there exists a $ g\in \Lambda^\beta _\mathcal{L}$ such that 
         \begin{align*}
            u(\cdot,t)\overset{W^\ast}{\rightarrow} g(t\rightarrow 0)
        \end{align*}
        in the sense of weak$^\ast$ convergence regarded as the dual of $H^p, \,p=\frac{n}{n+\beta}$.
    \end{enumerate}
\end{theorem}
\begin{proof}
    We first prove (i). Let $t_1,t_2>0$, for $f\in C_c^\infty(\rn),\varphi\in \mathcal{S}(\rn)$, after extending $f$ to $F\in C_c^\infty(\rnp)$, we can write
    \begin{align*}
        &\left| \int_{\rn}\left( \mathcal{D}f(x,t_1)-\mathcal{D}f(x,t_2) \right)\varphi(x)dx \right|\\\le& \left| \int_{\rn}\int_{\rnp_-}A(\xi,\tau)\nabla_{\xi} \left( \Gamma(x,t_1|\xi,\tau)-\Gamma(x,t_2|\xi,\tau) \right)\nabla F(\xi,\tau) \varphi (x)d\xi d\tau dx  \right|\\&+\left| \int_{\rn}\int_{\rnp_-}V(\xi)\left( \Gamma(x,t_1|\xi,\tau)-\Gamma(x,t_2|\xi,\tau) \right)F(\xi,\tau)\varphi(x) d\xi d\tau dx \right|\\
        \le &C_{F}\|\varphi\|_1\sup_{x}\left( \int_{\supp F\cap \rnp_-}\left| \nabla_{V,(\xi,\tau)}\left( \Gamma(x,t_1|\xi,\tau)-\Gamma(x,t_2|\xi,\tau) \right) \right|^2 d\xi d\tau \right)^\frac{1}{2},
    \end{align*}
    therefore it suffices to prove the boundedness of $$\int_{\supp F\cap \rnp_-}\left| \nabla_V\left( \Gamma(x,t_1|\xi,\tau)-\Gamma(x,t_2|\xi,\tau) \right) \right|^2 d\xi d\tau. $$ Using similar methods in \cite{SmallCarleson} we get 
    \begin{align}\label{convergence of double layer}
\left| \int_{\rn}\left( \mathcal{D}f(x,t_1)-\mathcal{D}f(x,t_2) \right)\varphi(x)dx \right|\le C_{f}\left( |t_1-t_2|^\alpha +\max\left\{ t_1,t_2 \right\}\right)\|\varphi\|_1. 
    \end{align}

    Then we consider (ii), if $f\in L^{p^\prime}$, from $\|\calN (\mathcal{D}f)\|_{p^\prime}\le C\|f\|_{p^\prime}$ we have $\|\mathcal{D}f(\cdot,t)\|_{p^\prime}\le C\|f\|_{p^\prime}$, thus there exists a subsequence $\mathcal{D}f(x,t_k)\rightarrow g(x)$ for some $g\in L^{p^\prime}$. If $f\in C_c^\infty$ we can immediately get $\mathcal{D}f(\cdot,t)\rightarrow g$ both in the weak sense and in $L^{p^\prime}$ sense on compact subsets. If $f$ is not smooth or compactly supported, we can approximate $f$ in $L^{p^\prime}$ by a sequence $f_k\in C_c^\infty$  then convergence follows by noticing $\|\mathcal{D}(f-f_k)(\cdot,t)\|_{p^\prime}\le \|f-f_k\|_{p^\prime}$ uniformly in $t$ as a consequence of maximal function inequality.

    Finally we discuss (iii). Let $f\in \Lambda_\mathcal{L}^\beta$, since $\sup_{t>0}\|\mathcal{D}f(\cdot,t)\|_{\Lambda^\beta_\mathcal{L}}\le C\|f\|_{\Lambda_\mathcal{L}^\beta}$, there exists a subsequence $t_k\rightarrow 0$ and a $g\in \Lambda_\mathcal{L}^\beta$ such that $\mathcal{D}f(\cdot,t_k)\rightarrow g$ in the weak$\ast$ sense. Thus it only requires us to prove $ \int_{\rn} \mathcal{D}f(x,t)a(x)dx$ is Cauchy with respect to $t$ for every atom $a\in H^p_\mathcal{L}$ supported in $Q_r(x_0)$. Letting $f=f\chi _{Q_{2^{k_0}}(x_0)}+\sum_{k=k_0+1}^\infty f\chi_{\Theta_{2^k r}(x_0)}\defeq f_0+\sum_{k=k_0+1}^\infty f_k$, then for sufficiently large $k_0$ such that $2^{k_0} r>\rho(x_0)$, by local H\"older continuity we have
    \begin{align*}
        \left| \int_{Q_r(x_0)}\left( \mathcal{D}f_k(x,t_1)-\mathcal{D}f_k(x,t_2) \right)a(x)dx \right|\le C 2^{-\alpha k}2^{\beta k}\|f\|_{\Lambda^\beta_\mathcal{L}},
    \end{align*} 
    uniformly for $|t_1-t_2|<r$. Thus we have
    \begin{align*}
        &\limsup_{t_1,t_2\rightarrow 0}\left| \int_{Q_r(x_0)}\left( \mathcal{D}f(x,t_1)-\mathcal{D}f(x,t_2) \right)a(x)dx \right|\\\le& \limsup_{t_1,t_2\rightarrow 0}\left| \int_{Q_r(x_0)}\left( \mathcal{D}f_{k_0}(x,t_1)-\mathcal{D}f_{k_0}(x,t_2) \right)a(x)dx \right|+\sum_{k=k_0+1}^\infty2^{(\beta-\alpha)k}\|f\|_{\Lambda^\beta_\mathcal{L}}\\
        \le & C2^{(\beta-\alpha)k_0}\|f\|_{\Lambda^\beta_\mathcal{L}},
    \end{align*}
    letting $k_0\rightarrow \infty$ the proof finishes.
\end{proof}

\bibliographystyle{plain}
\bibliography{schrodingerbib}

@article {NeumannSchShen,
    AUTHOR = {Shen, Zhong Wei},
     TITLE = {On the {N}eumann problem for {S}chr\"odinger operators in
              {L}ipschitz domains},
   JOURNAL = {Indiana Univ. Math. J.},
  FJOURNAL = {Indiana University Mathematics Journal},
    VOLUME = {43},
      YEAR = {1994},
    NUMBER = {1},
     PAGES = {143--176},
      ISSN = {0022-2518,1943-5258},
   MRCLASS = {35J10},
  MRNUMBER = {1275456},
MRREVIEWER = {Karl-Josef\ Witsch},
       DOI = {10.1512/iumj.1994.43.43007},
       URL = {https://doi.org/10.1512/iumj.1994.43.43007},
}

@article {LpShen,
    AUTHOR = {Shen, Zhong Wei},
     TITLE = {{$L^p$} estimates for {S}chr\"odinger operators with certain
              potentials},
   JOURNAL = {Ann. Inst. Fourier (Grenoble)},
  FJOURNAL = {Universit\'e{} de Grenoble. Annales de l'Institut Fourier},
    VOLUME = {45},
      YEAR = {1995},
    NUMBER = {2},
     PAGES = {513--546},
      ISSN = {0373-0956,1777-5310},
   MRCLASS = {35J10 (42B20)},
  MRNUMBER = {1343560},
MRREVIEWER = {V.\ S.\ Rabinovich},
       DOI = {10.5802/aif.1463},
       URL = {https://doi.org/10.5802/aif.1463},
}

@article {RegSchrodingerTao,
    AUTHOR = {Tao, Xiangxing},
     TITLE = {The regularity problems with data in {H}ardy-{S}obolev spaces
              for singular {S}chr\"odinger equation in {L}ipschitz domains},
   JOURNAL = {Potential Anal.},
  FJOURNAL = {Potential Analysis. An International Journal Devoted to the
              Interactions between Potential Theory, Probability Theory,
              Geometry and Functional Analysis},
    VOLUME = {36},
      YEAR = {2012},
    NUMBER = {3},
     PAGES = {405--428},
      ISSN = {0926-2601,1572-929X},
   MRCLASS = {35J10 (31B25 35B65 35J75)},
  MRNUMBER = {2892582},
       DOI = {10.1007/s11118-011-9233-1},
       URL = {https://doi.org/10.1007/s11118-011-9233-1},
}

@article {NeumannSchTao,
    AUTHOR = {Tao, Xiangxing and Wang, Henggeng},
     TITLE = {On the {N}eumann problem for the {S}chr\"odinger equations
              with singular potentials in {L}ipschitz domains},
   JOURNAL = {Canad. J. Math.},
  FJOURNAL = {Canadian Journal of Mathematics. Journal Canadien de
              Math\'ematiques},
    VOLUME = {56},
      YEAR = {2004},
    NUMBER = {3},
     PAGES = {655--672},
      ISSN = {0008-414X,1496-4279},
   MRCLASS = {35J10 (42B20)},
  MRNUMBER = {2057291},
MRREVIEWER = {Steven\ George\ Krantz},
       DOI = {10.4153/CJM-2004-030-9},
       URL = {https://doi.org/10.4153/CJM-2004-030-9},
}

@article {MorrisTurner,
    AUTHOR = {Morris, Andrew J. and Turner, Andrew J.},
     TITLE = {Solvability for non-smooth {S}chr\"odinger equations with
              singular potentials and square integrable data},
   JOURNAL = {J. Funct. Anal.},
  FJOURNAL = {Journal of Functional Analysis},
    VOLUME = {288},
      YEAR = {2025},
    NUMBER = {1},
     PAGES = {Paper No. 110680, 95},
      ISSN = {0022-1236,1096-0783},
   MRCLASS = {35J25 (35J10 42B37 47A60 47D06)},
  MRNUMBER = {4799317},
       DOI = {10.1016/j.jfa.2024.110680},
       URL = {https://doi.org/10.1016/j.jfa.2024.110680},
}

@article {KenigPipher,
    AUTHOR = {Kenig, Carlos E. and Pipher, Jill},
     TITLE = {The {N}eumann problem for elliptic equations with nonsmooth
              coefficients},
   JOURNAL = {Invent. Math.},
  FJOURNAL = {Inventiones Mathematicae},
    VOLUME = {113},
      YEAR = {1993},
    NUMBER = {3},
     PAGES = {447--509},
      ISSN = {0020-9910,1432-1297},
   MRCLASS = {35J25},
  MRNUMBER = {1231834},
MRREVIEWER = {Bruno\ Franchi},
       DOI = {10.1007/BF01244315},
       URL = {https://doi.org/10.1007/BF01244315},
}

@article {JiangLiSchrodinger,
    AUTHOR = {Jiang, Renjin and Li, Bo},
     TITLE = {Dirichlet problem for {S}chr\"odinger equation with the
              boundary value in the {BMO} space},
   JOURNAL = {Sci. China Math.},
  FJOURNAL = {Science China. Mathematics},
    VOLUME = {65},
      YEAR = {2022},
    NUMBER = {7},
     PAGES = {1431--1468},
      ISSN = {1674-7283,1869-1862},
   MRCLASS = {43A85 (35J25 42B35)},
  MRNUMBER = {4444237},
       DOI = {10.1007/s11425-020-1834-1},
       URL = {https://doi.org/10.1007/s11425-020-1834-1},
}

@article {MethodOfLayerPotential,
    AUTHOR = {Hofmann, Steve and Mitrea, Marius and Morris, Andrew J.},
     TITLE = {The method of layer potentials in {$L^p$} and endpoint spaces
              for elliptic operators with {$L^\infty$} coefficients},
   JOURNAL = {Proc. Lond. Math. Soc. (3)},
  FJOURNAL = {Proceedings of the London Mathematical Society. Third Series},
    VOLUME = {111},
      YEAR = {2015},
    NUMBER = {3},
     PAGES = {681--716},
      ISSN = {0024-6115,1460-244X},
   MRCLASS = {35J25 (31B35 35B30 45B05 47G10 58J32 78A30)},
  MRNUMBER = {3396088},
MRREVIEWER = {Jukka\ Kemppainen},
       DOI = {10.1112/plms/pdv035},
       URL = {https://doi.org/10.1112/plms/pdv035},
}

@article {SmallCarleson,
    AUTHOR = {Hofmann, Steve and Mayboroda, Svitlana and Mourgoglou,
              Mihalis},
     TITLE = {Layer potentials and boundary value problems for elliptic
              equations with complex {$L^\infty$} coefficients satisfying
              the small {C}arleson measure norm condition},
   JOURNAL = {Adv. Math.},
  FJOURNAL = {Advances in Mathematics},
    VOLUME = {270},
      YEAR = {2015},
     PAGES = {480--564},
      ISSN = {0001-8708,1090-2082},
   MRCLASS = {35J15 (35B45 35B65)},
  MRNUMBER = {3286542},
MRREVIEWER = {Rodica\ Luca},
       DOI = {10.1016/j.aim.2014.11.009},
       URL = {https://doi.org/10.1016/j.aim.2014.11.009},
}

@article {CampanatoSobolevSchrodinger,
    AUTHOR = {Huang, Jizheng and Li, Pengtao and Liu, Yu},
     TITLE = {Extension of {C}ampanato-{S}obolev type spaces associated with
              {S}chr\"odinger operators},
   JOURNAL = {Ann. Funct. Anal.},
  FJOURNAL = {Annals of Functional Analysis},
    VOLUME = {11},
      YEAR = {2020},
    NUMBER = {2},
     PAGES = {314--333},
      ISSN = {2639-7390,2008-8752},
   MRCLASS = {42B35 (35J10 42B25)},
  MRNUMBER = {4091418},
MRREVIEWER = {Norbert\ Ortner},
       DOI = {10.1007/s43034-019-00005-4},
       URL = {https://doi.org/10.1007/s43034-019-00005-4},
}

@article {MourgoglouBoundaryLayers,
    AUTHOR = {Auscher, Pascal and Mourgoglou, Mihalis},
     TITLE = {Boundary layers, {R}ellich estimates and extrapolation of
              solvability for elliptic systems},
   JOURNAL = {Proc. Lond. Math. Soc. (3)},
  FJOURNAL = {Proceedings of the London Mathematical Society. Third Series},
    VOLUME = {109},
      YEAR = {2014},
    NUMBER = {2},
     PAGES = {446--482},
      ISSN = {0024-6115,1460-244X},
   MRCLASS = {35J57 (35A01 35B45 42B25 42B35)},
  MRNUMBER = {3254931},
MRREVIEWER = {Juha\ K.\ Kinnunen},
       DOI = {10.1112/plms/pdu008},
       URL = {https://doi.org/10.1112/plms/pdu008},
}

@article {WeightedMaximalRegularityAuscher,
    AUTHOR = {Auscher, Pascal and Axelsson, Andreas},
     TITLE = {Weighted maximal regularity estimates and solvability of
              non-smooth elliptic systems {I}},
   JOURNAL = {Invent. Math.},
  FJOURNAL = {Inventiones Mathematicae},
    VOLUME = {184},
      YEAR = {2011},
    NUMBER = {1},
     PAGES = {47--115},
      ISSN = {0020-9910,1432-1297},
   MRCLASS = {35J57 (35A01 35B65)},
  MRNUMBER = {2782252},
MRREVIEWER = {Siegfried\ Carl},
       DOI = {10.1007/s00222-010-0285-4},
       URL = {https://doi.org/10.1007/s00222-010-0285-4},
}

@article {WeightedMaximalRegularityAuscher2,
    AUTHOR = {Auscher, Pascal and Ros\'en, Andreas},
     TITLE = {Weighted maximal regularity estimates and solvability of
              nonsmooth elliptic systems, {II}},
   JOURNAL = {Anal. PDE},
  FJOURNAL = {Analysis \& PDE},
    VOLUME = {5},
      YEAR = {2012},
    NUMBER = {5},
     PAGES = {983--1061},
      ISSN = {2157-5045,1948-206X},
   MRCLASS = {35J57 (35A01 35B65 42B37)},
  MRNUMBER = {3022848},
MRREVIEWER = {Siegfried\ Carl},
       DOI = {10.2140/apde.2012.5.983},
       URL = {https://doi.org/10.2140/apde.2012.5.983},
}

@article {BuiDuongHardySpace,
    AUTHOR = {Bui, The Anh and Duong, Xuan Thinh and Ky, Luong Dang},
     TITLE = {Hardy spaces associated to critical functions and applications
              to {$T1$} theorems},
   JOURNAL = {J. Fourier Anal. Appl.},
  FJOURNAL = {The Journal of Fourier Analysis and Applications},
    VOLUME = {26},
      YEAR = {2020},
    NUMBER = {2},
     PAGES = {Paper No. 27, 67},
      ISSN = {1069-5869,1531-5851},
   MRCLASS = {42B35 (42B20 42B30)},
  MRNUMBER = {4072659},
MRREVIEWER = {Akio\ Arimoto},
       DOI = {10.1007/s00041-020-09731-z},
       URL = {https://doi.org/10.1007/s00041-020-09731-z},
}

@article {BMOLbongioanni,
    AUTHOR = {Bongioanni, B. and Harboure, E. and Salinas, O.},
     TITLE = {Riesz transforms related to {S}chr\"odinger operators acting
              on {BMO} type spaces},
   JOURNAL = {J. Math. Anal. Appl.},
  FJOURNAL = {Journal of Mathematical Analysis and Applications},
    VOLUME = {357},
      YEAR = {2009},
    NUMBER = {1},
     PAGES = {115--131},
      ISSN = {0022-247X,1096-0813},
   MRCLASS = {31B15 (35J10 42B25 46E15)},
  MRNUMBER = {2526811},
MRREVIEWER = {Maria\ A.\ Ragusa},
       DOI = {10.1016/j.jmaa.2009.03.048},
       URL = {https://doi.org/10.1016/j.jmaa.2009.03.048},
}

@article {SneibergExtrapolation,
    AUTHOR = {Kalton, Nigel and Mitrea, Marius},
     TITLE = {Stability results on interpolation scales of quasi-{B}anach
              spaces and applications},
   JOURNAL = {Trans. Amer. Math. Soc.},
  FJOURNAL = {Transactions of the American Mathematical Society},
    VOLUME = {350},
      YEAR = {1998},
    NUMBER = {10},
     PAGES = {3903--3922},
      ISSN = {0002-9947,1088-6850},
   MRCLASS = {46M35 (35J25 47A53 47F05)},
  MRNUMBER = {1443193},
MRREVIEWER = {Mieczys\l aw\ Masty\l o},
       DOI = {10.1090/S0002-9947-98-02008-X},
       URL = {https://doi.org/10.1090/S0002-9947-98-02008-X},
}

@article {SneibergExtrapolationOriginal,
    AUTHOR = {Sneiberg, I. Ja.},
     TITLE = {Spectral properties of linear operators in interpolation
              families of {B}anach spaces},
   JOURNAL = {Mat. Issled.},
  FJOURNAL = {Akademiya Nauk Moldavskoi\ SSR. Institut Matematiki s
              Vychislitel\cprime nym Tsentrom. Matematicheskie
              Issledovaniya},
    NUMBER = {2(32)},
    VOLUME = {9},
      YEAR = {1974},
     PAGES = {214--229, 254--255},
      ISSN = {0542-9994},
   MRCLASS = {47A10 (46M35 47B30)},
  MRNUMBER = {634681},
MRREVIEWER = {E.\ Gerlach},
}

@article {DefinitionTentSpaces,
    AUTHOR = {Coifman, R. R. and Meyer, Y. and Stein, E. M.},
     TITLE = {Some new function spaces and their applications to harmonic
              analysis},
   JOURNAL = {J. Funct. Anal.},
  FJOURNAL = {Journal of Functional Analysis},
    VOLUME = {62},
      YEAR = {1985},
    NUMBER = {2},
     PAGES = {304--335},
      ISSN = {0022-1236},
   MRCLASS = {46E30 (42B25 46E99)},
  MRNUMBER = {791851},
MRREVIEWER = {J\"oran\ Bergh},
       DOI = {10.1016/0022-1236(85)90007-2},
       URL = {https://doi.org/10.1016/0022-1236(85)90007-2},
}

@article {NewPoincareInequality,
    AUTHOR = {Hurri-Syrj\"anen, Ritva},
     TITLE = {An improved {P}oincar\'e{} inequality},
   JOURNAL = {Proc. Amer. Math. Soc.},
  FJOURNAL = {Proceedings of the American Mathematical Society},
    VOLUME = {120},
      YEAR = {1994},
    NUMBER = {1},
     PAGES = {213--222},
      ISSN = {0002-9939,1088-6826},
   MRCLASS = {46E35 (26D20)},
  MRNUMBER = {1169032},
       DOI = {10.2307/2160188},
       URL = {https://doi.org/10.2307/2160188},
}

@article {GengSchrodinger,
    AUTHOR = {Geng, Jun and Xu, Ziyi},
     TITLE = {On the {S}chr\"odinger equations with {$B_\infty$} potentials
              in the region above a {L}ipschitz graph},
   JOURNAL = {Math. Z.},
  FJOURNAL = {Mathematische Zeitschrift},
    VOLUME = {310},
      YEAR = {2025},
    NUMBER = {1},
     PAGES = {Paper No. 6, 30},
      ISSN = {0025-5874,1432-1823},
   MRCLASS = {35J10 (35B45 35B65 35J25)},
  MRNUMBER = {4879084},
MRREVIEWER = {Jiazheng\ Zhou},
       DOI = {10.1007/s00209-025-03715-9},
       URL = {https://doi.org/10.1007/s00209-025-03715-9},
}

@article {BenAli,
    AUTHOR = {Auscher, Pascal and Ben Ali, Besma},
     TITLE = {Maximal inequalities and {R}iesz transform estimates on
              {$L^p$} spaces for {S}chr\"odinger operators with nonnegative
              potentials},
   JOURNAL = {Ann. Inst. Fourier (Grenoble)},
  FJOURNAL = {Universit\'e{} de Grenoble. Annales de l'Institut Fourier},
    VOLUME = {57},
      YEAR = {2007},
    NUMBER = {6},
     PAGES = {1975--2013},
      ISSN = {0373-0956,1777-5310},
   MRCLASS = {35J10 (42B20)},
  MRNUMBER = {2377893},
       DOI = {10.5802/aif.2320},
       URL = {https://doi.org/10.5802/aif.2320},
}

@misc {XTangSchrodinger,
    AUTHOR = {Xiao, Botian and Tang, Lin},
     TITLE = {Solvability of boundary value problem for {S}chr\"odinger Equations with reverse {H}\"older potentials on  {$L^p$} and endpoint spaces},
      YEAR = {Manuscript},
       URL = {Manuscript},
}

@incollection {KenigPipher2,
    AUTHOR = {Kenig, Carlos E. and Pipher, Jill},
     TITLE = {The {N}eumann problem for elliptic equations with nonsmooth
              coefficients. {II}},
      NOTE = {A celebration of John F. Nash, Jr.},
   JOURNAL = {Duke Math. J.},
  FJOURNAL = {Duke Mathematical Journal},
    VOLUME = {81},
      YEAR = {1995},
    NUMBER = {1},
     PAGES = {227--250},
      ISSN = {0012-7094,1547-7398},
   MRCLASS = {35J25 (35B20 35R05)},
  MRNUMBER = {1381976},
MRREVIEWER = {Bruno\ Franchi},
       DOI = {10.1215/S0012-7094-95-08112-5},
       URL = {https://doi.org/10.1215/S0012-7094-95-08112-5},
}
\end{document}